\documentclass[12pt]{amsart}
\usepackage[utf8]{inputenc}

\usepackage{geometry}
\usepackage{lmodern}
\usepackage[stretch=10]{microtype}
\usepackage{graphicx}
\usepackage{tikz-cd}
\usepackage{appendix}

\usepackage{tikz}
\usepackage{amsmath,amssymb}
\definecolor{curveblue}{HTML}{166088}
\definecolor{specialred}{HTML}{AF394B}
\definecolor{sheetgreen}{HTML}{278775}

\usepackage{amsmath}
\usepackage{amssymb}
\usepackage{amsthm}

\numberwithin{equation}{section}

\usepackage[matrix,arrow,cmtip]{xy}
\usepackage{bbm}
\usepackage[shortlabels]{enumitem}
\PassOptionsToPackage{hyphens}{url}
\usepackage[bookmarksnumbered,bookmarksdepth=2,bookmarksopen,colorlinks,linkcolor=black,citecolor=black,urlcolor=black,linktoc=all]{hyperref}
\usepackage[capitalise]{cleveref}

\newcommand{\bA}{\mathbb{A}}
\newcommand{\bC}{\mathbb{C}}

\newcommand{\bG}{\mathbb{G}}

\newcommand{\bL}{\mathbb{L}}
\newcommand{\bN}{\mathbb{N}}
\newcommand{\bP}{\mathbb{P}}
\newcommand{\bQ}{\mathbb{Q}}
\newcommand{\bR}{\mathbb{R}}

\newcommand{\bV}{\mathbb{V}}

\newcommand{\bZ}{\mathbb{Z}}

\newcommand{\Af}{\mathbf A_f}

\newcommand{\cA}{\mathcal{A}}
\newcommand{\cB}{\mathcal{B}}

\newcommand{\cD}{\mathcal{D}}
\newcommand{\cE}{\mathcal{E}}
\newcommand{\cF}{\mathcal{F}}

\newcommand{\cH}{\mathcal{H}}

\newcommand{\cL}{\mathcal{L}}

\newcommand{\cO}{\mathcal{O}}

\newcommand{\cX}{\mathcal{X}}

\newcommand{\gG}{\mathbf{G}}
\newcommand{\gGL}{\mathbf{GL}}
\newcommand{\gGSp}{\mathbf{GSp}}

\newcommand{\gH}{\mathbf{H}}
\newcommand{\gL}{\mathbf{L}}
\newcommand{\gM}{\mathbf{M}}

\newcommand{\gMT}{\mathbf{MT}}

\newcommand{\gSp}{\mathbf{Sp}}

\newcommand{\gT}{\mathbf{T}}

\newcommand{\gX}{\mathbf{X}}
\newcommand{\gZ}{\mathbf{Z}}

\newcommand{\Hdg}{\textnormal{Hdg}}
\newcommand{\HL}{\textnormal{HL}}

\DeclareMathOperator{\disc}{disc}
\DeclareMathOperator{\End}{End}
\DeclareMathOperator{\Gal}{Gal}

\renewcommand{\Im}{\mathop{\mathrm{Im}}}

\newcommand{\ad}{\mathrm{ad}}

\newcommand{\an}{\mathrm{an}}

\newcommand{\id}{\mathrm{id}}

\newtheorem{lemma}{Lemma}[section]
\AddToHook{env/lemma/begin}{\crefalias{lemma}{lemma}}
\newtheorem{proposition}[lemma]{Proposition}
\AddToHook{env/proposition/begin}{\crefalias{lemma}{proposition}}
\newtheorem{theorem}[lemma]{Theorem}
\AddToHook{env/theorem/begin}{\crefalias{lemma}{theorem}}
\newtheorem{corollary}[lemma]{Corollary}
\AddToHook{env/corollary/begin}{\crefalias{lemma}{corollary}}

\AddToHook{env/conjecture/begin}{\crefalias{lemma}{conjecture}}
\Crefname{conjecture}{Conjecture}{Conjectures} 

\Crefname{claim}{Claim}{Claims}
\newtheorem*{lemma*}{Lemma}
\newtheorem*{proposition*}{Proposition}
\newtheorem*{theorem*}{Theorem}
\newtheorem*{corollary*}{Corollary}
\newtheorem*{claim*}{Claim}

\theoremstyle{definition}
\newtheorem{definition}[lemma]{Definition}
\newtheorem{question}[lemma]{Question}
\newtheorem{remark}[lemma]{Remark}
\AddToHook{env/remark/begin}{\crefalias{lemma}{remark}}

\usepackage{ifthen}
\newcounter{constant}

\newcommand{\newC}[1]{%
   \ifthenelse{\equal{#1}{*}} {%
      \stepcounter{constant} c_{\theconstant}%
   } {%
      \refstepcounter{constant} c_{\theconstant} \label{C:#1}%
   }%
}

\usepackage{color}

\newcommand{\Qbar}{\overline{\bQ}}

\title{On the likelihood of likely intersections}

\author{Gregorio Baldi, Gal Binyamini, Christopher Daw, and David Urbanik}

\newcommand{\Addresses}{{
  \bigskip
  \footnotesize

\textsc{CNRS, IMJ-PRG, Sorbonne Universit\'{e}, 4 place Jussieu, 75005 Paris, France}\par\nopagebreak
  \textit{E-mail address}, G.~Baldi: \texttt{baldi@imj-prg.fr} 

  \medskip

 \textsc{The Weizmann Institute of Science, Rehovot, Israel}\par\nopagebreak
  \textit{E-mail address}, G.~Binyamini: \texttt{gal.binyamini@weizmann.ac.il} 

  \medskip 

   \textsc{University of Reading, Mathematics Building, Pepper Lane, Whiteknights, Reading, RG6 6AX, UK}\par\nopagebreak
  \textit{E-mail address}, C.~Daw: \texttt{chris.daw@reading.ac.uk} 

  \medskip 
  
\textsc{Rice University. 6100 Main St MS 136, Houston, TX 77005 (United States)}\par\nopagebreak
  \textit{E-mail address}, D.~Urbanik: \texttt{du8@rice.edu}
}}

\address{}

\email{}

\dedicatory{}

\subjclass[]{}

\date{\today}

\begin{document}

\begin{abstract}
We study the occurrence of prescribed Mumford--Tate groups in algebraic families
of abelian varieties. Let $V\subset\mathcal{A}_g$ be an irreducible Hodge-generic subvariety defined
over a number field, and let $Z$ be a special subvariety of complementary dimension. We prove that the isolated
intersection points of $V$ with Hecke translates of $Z$ whose Mumford--Tate group is conjugate over $\mathbb{Q}$ to the Mumford--Tate group of $Z$ are analytically dense in $V$. Moreover, outside the
anomalous locus, such points have asymptotic proportion one among the distinct
intersection points arising from Hecke correspondences of degree at most $D$, as $D$
tends to infinity. The proof compares a sub-polynomial arithmetic upper bound for
atypical points with a polynomial geometric lower bound. Possibly of independent interest, we obtain a generalization of the Masser--W\"ustholz endomorphism estimates and a height bound
for Hecke correspondences extending classical estimates of Mahler and Cohen. We also
give applications to Jacobians and intermediate Jacobians.
\end{abstract}
\maketitle

\tableofcontents

\section{Introduction}

\subsection{Motivation and background}\label{intro1.1}

Let $A$ be a complex principally polarized abelian variety
(ppav) of dimension $g>0$. A natural way to measure
\emph{how many} Hodge classes occur in the cohomology of $A$
and its powers is through its \emph{Mumford--Tate group}.
This is a reductive $\bQ$-group $\mathbf{G}_A$, naturally
contained in $\mathbf{GSp}(H^1(A,\bQ))$, where the symplectic
form comes from the polarization of $A$. It is the stabilizer
of all rational Hodge tensors appearing in tensor constructions
obtained from $H^1(A,\bQ)$ and its dual. A notable example of such Hodge tensors is given by the endomorphisms of $A$, and $\mathbf{G}_A$ is a
torus if and only if $A$ has complex multiplication.
The Mumford--Tate group plays a central role in the Hodge,
Tate, and Mumford--Tate conjectures; we refer to
\cite[Section 2]{2026arXiv260608882B} for an introduction.

Mumford--Tate groups are also associated to subvarieties of the moduli
space $\mathcal{A}_g$ of ppav of dimension $g$. The space
$\mathcal{A}_g$ is a Shimura variety, equipped with a collection
of \emph{special subvarieties} (namely, the Shimura subvarieties).
The smallest special subvariety containing the point $[A]\in\cA_g$
is associated with $\mathbf{G}_A$, and every abelian variety parameterized by this special subvariety carries the Hodge tensors stabilized by $\mathbf{G}_{A}$. This viewpoint, originating
in the work of Shimura, provides a natural way to construct
many abelian varieties with interesting Hodge classes, including
abelian varieties of Weil type (a topic of much recent interest due to work of Markman \cite{2025arXiv250203415M}) and the examples constructed
by Mumford \cite{zbMATH03271259}. Proving that the Hodge classes constructed in this way are algebraic is generally much harder than showing they exist. This makes it particularly desirable
to find \emph{explicit} examples for which such algebraicity questions
can be studied.

A famous illustration is a question attributed to Serre.
In the 1960s, Mumford constructed abelian fourfolds $A$ with
endomorphism ring $\bZ$ but with exceptional Hodge classes
in $H^4(A^2,\bQ)$. Serre asked whether such examples could be
realized as Jacobians. Geometrically, this amounts to
intersecting the Torelli locus $\mathcal{M}_4$, which has
codimension one in $\mathcal{A}_4$, with a certain Shimura
curve and finding intersection points that are
\emph{Hodge generic} in the corresponding Shimura curve. This question was
addressed in \cite[Section 11]{2021arXiv210708838B}\footnote{As we will see in a moment, these questions are related to the \emph{Zilber-Pink conjecture}. In \emph{op. cit.} the authors argue that the intersection between $\mathcal{M}_4$ and Hecke translates of certain Shimura curves cannot be CM too often, since otherwise one would contradict the André--Oort conjecture. In our paper we will actually prove statements like this one, without invoking the André-Oort theorem.}, and explicit
families have since been constructed in
\cite{2025arXiv251000093B}.

The questions studied in this paper arise from this circle
of ideas, together with the conjectural density of the
\emph{typical Hodge locus} formulated in
\cite[Conj.~2.7]{2021arXiv210708838B}. In fact, we will prove the aforementioned conjecture for families of abelian varieties. The case of the moduli
space of curves is also discussed extensively in
\cite[Secs.~2.11, 3, and 6]{2025arXiv250206366B}.
Throughout, when viewing $\mathcal{M}_g$ inside
$\mathcal{A}_g$, we mean its image under the Torelli map.

\subsection{General question and main result}

The preceding examples lead to the following general question.
Let $V\subset\mathcal{A}_g$ be an irreducible Hodge generic algebraic
subvariety defined over a number field, and let
$(\gH,\gX_\gH)$ be the generic Shimura datum of a Shimura
subvariety $Z\subset\mathcal{A}_g$. Consider
\begin{equation}\label{eqVH}
    V(\gH):=
    \left\{
        p\in V(\Qbar):
        \gMT(p)=\gamma\gH\gamma^{-1}
        \text{ for some }
        \gamma\in\mathbf{GSp}_{2g}(\bQ)
    \right\},
\end{equation}
where $\gMT(p)$ denotes the Mumford--Tate group of the abelian variety associated with $p$.
Geometrically, this is the locus of algebraic points at
which $V$ meets a Hecke translate of $Z$ without a drop in its Mumford--Tate group. 

\begin{question}\label{mainquestion}
For which $\gH$ is $V(\gH)$ analytically dense in $V$?
\end{question}

A similar question can be asked for any variety supporting
a variation of Hodge structures (or more generally a mixed
variation). It is closely related to the distribution of
the Hodge locus studied in
\cite[Secs.~1 and 2]{2021arXiv210708838B}.
An additional arithmetic feature here is that we ask for
$\Qbar$-points rather than arbitrary complex points.

As the example of Mumford and Serre suggests, one expects
the answer to depend on the dimensions and the relative
position of the relevant Hodge data. Another classical
example is obtained by taking $V=\mathcal{M}_g$ and $Z$ to
be the image of
$\mathcal{A}_{g-1}\times\mathcal{A}_1$ in $\mathcal{A}_g$.
In this case, $V(\gH)$ is \emph{contained in} the locus of
curves defined over $\Qbar$ whose Jacobians contain
an elliptic curve. The latter locus is known to be
analytically dense by, e.g. \cite{zbMATH01142999}.
This agrees with the dimension heuristic, since
\[
    \dim\mathcal{M}_g+
    \dim(\mathcal{A}_{g-1}\times\mathcal{A}_1)
    >\dim\mathcal{A}_g.
\]
The distinction expressed by ``contained in'' is central
to our question.

\begin{remark}
The locus in \eqref{eqVH} is contained in the larger set
\[
    \left\{
        p\in V(\Qbar):
        \gMT(p)\subseteq
        \gamma\gH\gamma^{-1}
        \text{ for some }
        \gamma\in\mathbf{GSp}_{2g}(\bQ)
    \right\}.
\]
Geometrically, the larger locus consists of the algebraic
points in the intersections of $V$ with Hecke translates
of $Z$. Such a point may lie on a smaller special
subvariety of the translate. Membership in $V(\gH)$
requires that its Mumford--Tate group be exactly the
generic Mumford--Tate group of that translate.
\end{remark}

The Zilber--Pink conjecture would give a satisfactory
answer to Question \ref{mainquestion}: if
$\dim V+\dim\gX_\gH\geq\dim\mathcal{A}_g$,
then $V(\gH)$ is analytically dense in $V$, whereas, if
$\dim V+\dim\gX_\gH<\dim\mathcal{A}_g$,
then $V(\gH)$ is neither analytically nor Zariski dense
in $V$. The density statement is already known
unconditionally when
$\dim V+\dim\gX_\gH>\dim\mathcal{A}_g$ by the density results of Khelifa--Urbanik
\cite{KU:density}, which use Ax-Schanuel together with a geometric Zilber-Pink argument to produce an analytically dense collection of algebraic subvarieties of $V$ with Mumford--Tate group conjugate to $\gH$. Once these subvarieties are produced, one can apply density of algebraic Hodge
generic points in each such subvariety to get the analytic density of $V(\gH)$.\footnote{
The density of algebraic Hodge generic points can either be shown by analyzing the Galois representations associated to points in Shimura varieties (cf. the discussion in \cite[\S2.4]{2026arXiv260608882B}), or using the more general
\cite[Thm. 1.3]{2026arXiv260608882B}, which applies to any variation of Hodge structure coming from geometry. } For the geometric Zilber--Pink theorem, see
\cite{DR18, zbMATH08029944}
in the Shimura setting, and
\cite{2021arXiv210708838B,2024arXiv240616628B}
for more general variations of Hodge structures.
Recall that an intersection is called
\emph{atypical} when its dimension is larger than
expected. In the formulation relevant here, the
Zilber--Pink conjecture predicts that there are only
finitely many maximal atypical intersection components.
We refer to \cite{daw:survey, 2025arXiv250203071B} for background.

Our paper focuses on the remaining boundary case,
in which $V$ and $Z$ have complementary dimensions. 
\begin{figure}[htbp]
\centering
\begin{tikzpicture}[x=1cm,y=1cm,font=\normalsize,
                   line cap=round,line join=round]
\path[use as bounding box] (-1.2,-1.7) rectangle (12.8,7.3);
\draw[gray!70!black,line width=.85pt]
 (-.85,2.2) .. controls (-1.3,4.1) and (-.55,6.15) .. (1.1,6.55)
 .. controls (3.15,6.95) and (5.4,6.0) .. (7.5,6.55)
 .. controls (10.3,7.3) and (12.35,6.5) .. (12.2,4.05)
 .. controls (12.55,2.05) and (10.4,-.05) .. (8.4,-.15)
 .. controls (5.8,-.45) and (3.6,.45) .. (1.65,.3)
 .. controls (.15,.15) and (-.65,.8) .. (-.85,2.2) -- cycle;
\node[anchor=west] at (.65,6.1) {$\mathcal{A}_g$};

\fill[sheetgreen!12]
 (0,1.0)--(8.4,0.3)--(11.3,4.0)--(2.9,4.7)--cycle;
\draw[sheetgreen!65!black,line width=.8pt]
 (0,1.0)--(8.4,0.3)--(11.3,4.0)--(2.9,4.7)--cycle;
\node[sheetgreen!65!black,inner sep=3pt] at (2.9,5.05) {$Z_\gamma$};
\node[sheetgreen!65!black,align=center,font=\small,
      text width=4.4cm,inner sep=3pt] at (4.8,3.65)
 {\mbox{generic Mumford--Tate}\\group $\mathbf{H}$};

\draw[specialred,line width=1.35pt] (4.8,1.1)--(9.4,3.9);
\node[specialred,anchor=south east,inner sep=2pt] at (10.7,4.35)
 {$S'=\operatorname{Sh}_{\mathbf{MT}(q)}\subsetneq {\color{sheetgreen!65!black}Z_\gamma}$};

\draw[curveblue,line width=1.7pt] (0.7,5.55)
 .. controls (1.3,5.15) and (1.9,3.6) .. (2.5,2.7);
\draw[curveblue,line width=1.3pt,densely dashed] (2.5,2.7)
 .. controls (3.2,1.7) and (5.75,.9) .. (7.1,2.5);
\draw[curveblue,line width=1.7pt] (7.1,2.5)
 .. controls (8.0,3.55) and (8.5,5.8) .. (10.5,6.05);
\node[curveblue,anchor=west] at (10.65,6.05) {$V$};

\filldraw[fill=white,draw=curveblue,line width=1.3pt]
 (2.5,2.7) circle (3pt);
\filldraw[fill=specialred,draw=white,line width=.7pt]
 (7.1,2.5) circle (3.7pt);
\node[anchor=east,fill=white,inner sep=2pt] at (2.1,2.82) {$p$};
\node[anchor=west,fill=white,inner sep=2pt] at (7.42,2.87) {$q$};
\draw[gray!65,thin] (2.5,2.5)--(2.5,-.35);
\draw[gray!65,thin] (7.1,2.28)--(7.1,-.35);
\node[align=center,anchor=north,text width=5cm,font=\small]
 at (2.5,-.55)
 {$p$ typical intersection: \\$\mathbf{MT}(p)\simeq \mathbf{H}$};
\node[align=center,anchor=north,text width=5.5cm,font=\small]
 at (8.5,-.55)
 {$q\in S'$ supporting extra Hodge tensors\\
  $\mathbf{MT}(q) \neq \mathbf{H}$};
\end{tikzpicture}
\caption{}\label{figLabel}
\end{figure}

We can now state our main density result.

\begin{theorem}\label{thm:intro1}
Let $V\subset\mathcal{A}_g$ be an irreducible Hodge generic
subvariety defined over a number field.  If
    $\dim V+\dim\gX_\gH=\dim\mathcal{A}_g$,
    then $V(\gH)$ is analytically
    dense in $V$.

\end{theorem}

The Hodge genericity assumption will be weakened in the
main text; see the discussion preceding \Cref{teo:main}. In particular, we obtain the following consequence of the Zilber-Pink conjecture.

\begin{theorem}\label{BKUconj}
Let $V$ be an irreducible subvariety of a Shimura variety of abelian type. Assume that the adjoint group
of the generic Shimura datum of $V$ is $\bQ$-simple. Then its typical Hodge locus is either empty or
analytically dense in $V$. That is, \cite[Conjecture~2.7]{2021arXiv210708838B} holds true for variations of Hodge structures whose associated period domain is a Shimura variety of abelian type with $\mathbf{G}^\mathrm{ad}$ simple.
\end{theorem}

\subsection{Strategy of the proof}\label{sec:strategy}

We prove \Cref{thm:intro1} through a more precise
statistical result. Throughout this discussion, we
therefore assume
\[
    \dim V+\dim\gX_\gH=\dim\mathcal{A}_g.
\]
The precise statement appears in \Cref{teo:main}; its
informal content is as follows. A point $p\in T_\gamma Z$ is called \emph{Hodge generic} (in $T_\gamma Z$) if its Mumford--Tate group is equal to a conjugate of $\mathbf{H}$ (and \emph{non-Hodge generic}, otherwise).

\begin{theorem*}
When Hecke correspondences are ordered by degree, the
proportion of isolated intersection points in
$V\cap T_\gamma Z$ that are Hodge generic in $T_\gamma Z$
tends to one.
\end{theorem*}

The proof compares two counts, using a degree parameter
$D$ as in \Cref{teo:main}. The first gives an upper
bound for the non-Hodge generic intersection points, where
the Mumford--Tate group is smaller than expected.
The second gives a lower bound for the total number of
distinct intersection points.

The starting point is the typical-atypical
intersection framework. The union
$\bigcup_\gamma V\cap T_\gamma Z$ is analytically dense
in $V$, and the geometric Zilber--Pink theorem gives that the union of the positive-dimensional components of these intersections is not Zariski dense. This allows us to focus on isolated intersection points, whose arithmetic
complexity can be bounded.

\subsubsection*{Arithmetic count: few points acquire
additional Hodge tensors}
Recall that, thanks to Chevalley's theorem, a Mumford--Tate group can be expressed as the stabilizer of a Hodge vector in some tensor construction associated to $H^1(A,\bQ)$. Let $p$ be an isolated point of $V\cap T_\gamma Z$. We denote by $\disc(p)$ the absolute value of the discriminant of the lattice of Hodge tensors in some fixed tensor construction (as before).
The first step is to establish a polynomial bound
\[
    \disc(p)\leq cD^\delta,
\]
where $c,\delta>0$ depend on the fixed data.

To do so, we extend a famous result of Masser--W\"ustholz \cite{MW:endo} (which bounds the discriminant
of the endomorphism ring of $A$ in terms of the Faltings height $h_F(A)$ of $A$ and the degree of its field of definition) to the lattice $\Hdg_\bZ$ of Hodge tensors in an arbitrary tensor construction $W$ (on which we naturally inherit a polarization $Q_W)$:
\begin{theorem}
      Fix $g$ and a finite tensor construction $W$. There exist $c,\delta >0$ such that, for any principally polarized abelian variety $A$ of dimension $g$ defined over some number field $K$
    \begin{displaymath}
         \operatorname{disc}_{Q_W}(\Hdg_\bZ) \leq c\max\{[K:\bQ], h_F(A)\}^\delta.
    \end{displaymath}
\end{theorem}
Because $p$ is an isolated intersection point,
arithmetic B\'ezout reduces the required estimates to
bounds for the degrees and heights of the intersecting
varieties. For this, we obtain a new height bound for
Hecke correspondences, which also controls the heights
of the Hecke translates of the fixed subvariety $Z$.

This height bound for Hecke correspondences extends classical estimates of Mahler and Cohen
for modular correspondences; see
\cite{zbMATH03424093, zbMATH03859228} and a more recent result of Kieffer in the PEL case \cite{Kieffer}. We state it here after fixing the projective
embeddings used to define degrees and Chow heights. See \Cref{teo:chow-height} for the precise statement.
\begin{theorem}\label{intro:heightbound}
There exists $c>0$ such that every Hecke correspondence
$T_\gamma\subset\mathcal{A}_g\times\mathcal{A}_g$
has Chow height bounded by
\[
    c\,\deg(T_\gamma)\log\bigl(\deg(T_\gamma)\bigr).
\]
\end{theorem}

If $p$ is not Hodge generic, it lies on a proper special subvariety
of $T_\gamma Z$. In the complementary-dimensional
setting, this gives an atypical intersection.
The discriminant bound can then be used in the
Pila--Zannier strategy to show that
\begin{quote}
\emph{for every $\epsilon>0$, the number of atypical points in the counting problem is at most $c(\epsilon)D^\epsilon$.
}
\end{quote}
This is the \emph{arithmetic count};
see \Cref{teo:arith-counting}.

\subsubsection*{Geometric count: many distinct
intersection points}

It remains to show that the total number of distinct
intersection points grows faster than the atypical
count. To that end, we establish a lower bound
by a fixed positive power of $D$; see
\Cref{teo:geom-count}.

The argument is geometric. Intersection theory suggests
that increasing the degree of the translates should
produce increasing numbers of intersection points.
Turning this into a lower bound for \emph{distinct}
points requires additional work: intersection
multiplicities must be controlled, and the natural
maps defining the translates may have self-intersections.
A large intersection number could otherwise be
concentrated at relatively few points.

Using the unirationality of algebraic groups together
with o-minimality, we construct sufficiently many
translates for which these difficulties can be controlled.
The resulting polynomial lower bound dominates the
arithmetic bound $D^\epsilon$ when $\epsilon$ is
sufficiently small. This proves the statistical
genericity statement; the local form of the comparison
yields analytic density.

\subsection{Geometric applications}\label{intro:geomapp}

We now discuss some moduli-theoretic applications in the moduli spaces of curves and the moduli space of cubic threefolds. For simplicity, we focus on analytic density rather than the stronger statistical statements. More geometric applications of a similar nature are collected in the final \Cref{moregeomaplications}. For brevity, we present here only a few such results.

Recall that the Torelli locus $\mathcal{M}_g$ is Hodge generic in
$\mathcal{A}_g$. For $g\leq 3$, the Torelli locus is open and dense in
$\mathcal{A}_g$, so there is nothing to prove, but for $g\geq 4$,
the Torelli locus has positive codimension, and one
faces a genuine intersection problem. \Cref{thm:intro1} gives the following.

\begin{corollary}\label{corMgintro}
If
\[
    \dim\mathcal{M}_g+\dim\gX_\gH
    =\dim\mathcal{A}_g,
\]
then
$\mathcal{M}_g(\gH)$
is analytically dense in $\mathcal{M}_g$.
\end{corollary}

A concrete instance is the following.

\begin{corollary}
Let $K$ be a totally real number field of degree $6$
over $\bQ$. Then the locus
\[
    \operatorname{Jac}_K
    :=
    \left\{
        C\in\mathcal{M}_6(\Qbar):
        \operatorname{End}(J(C))^0\simeq K
    \right\}
\]
is analytically dense in $\mathcal{M}_6$.
\end{corollary}

\begin{proof}
Let $Z\subset\mathcal{A}_6$ be a Hilbert modular
subvariety associated with $K$. It has dimension $6$
and generic rational endomorphism algebra $K$.
Since
\[
    \dim\mathcal{M}_6+\dim Z
    =15+6=21=\dim\mathcal{A}_6,
\]
the assertion follows from \Cref{corMgintro}.
\end{proof}

\noindent Further questions of this kind are discussed in
\cite{2025arXiv250206366B}. Many of those lying beyond
the expected dimension range still require the full
Zilber--Pink conjecture.

Let $\mathcal{C}_3$ be the moduli space of smooth cubic threefolds. It has dimension 10 and naturally maps immersively to $\mathcal{A}_5$ (a 15-dimensional space), via the well-known \emph{intermediate Jacobian} construction, which we denote by $\operatorname{IJ}$. We can intersect the image against Hecke translates of (the image of) $\mathcal{A}_1\times \mathcal{A}_1 \times \mathcal{A}_1 \times \mathcal{A}_1 \times \mathcal{A}_1 $, to obtain the following.

\begin{corollary}
The locus of $[X] \in \mathcal{C}_3 (\Qbar)$ such that $\operatorname{IJ}(X)$ is isogenous to a product of five elliptic curves that are non-CM and pairwise non-isogenous is analytically dense in $\mathcal{C}_3$.
\end{corollary}

\subsection{Related work}

Our approach builds on the Pila--Zannier strategy
\cite{zbMATH05292756} for unlikely intersection problems;
see also \cite{DR18}. Its distinctive feature is the
comparison between an arithmetic upper bound for
atypical points and a geometric lower bound for
all intersection points. Two related ideas provide
useful context.

The first comes from bounded-height methods. In
studying the Zilber--Pink conjecture for a subvariety
$V\subset\mathbb{G}_m^n$, one can begin with intersections
with torsion translates of subtori of complementary
dimension, and then ask what changes when the dimension
of the subtori decreases by one. The latter intersections
are atypical. This perspective takes advantage of the
existence of subtori of every dimension, a feature
without a direct analogue in $\mathcal{A}_g$.
It appears in the work of Bombieri--Masser--Zannier
\cite{zbMATH05215293} and, subsequently, in Habegger's
work in the modular setting \cite{zbMATH05723514}. We refer also
to the work of Masser--Zannier \cite{zbMATH07168647}, in which they prove the existence of Hodge generic abelian varieties defined over a number field and not isogenous to any Jacobian using the related counts.

The second connection is with early approaches to
Manin--Mumford and Andr\'e--Oort, often known as the Hindry and Edixhoven strategies. Starting with a subvariety
containing many special points, one studies its
intersections with suitable multiplication or Hecke
translates. The special points provide common points
of these intersections, and comparison with B\'ezout
estimates for the degree of the intersection can force invariance under translation (which in turn implies specialness).
Our argument also compares arithmetic information
with geometric intersection counts, but does so to
establish the predominance of generic intersection
points. Further investigations of B\'ezout-type
questions in the Zilber--Pink setting appear in
\cite{2026arXiv260402186B}.

\subsection{Plan of the paper}
In \Cref{sec:prel}, we briefly collect preliminaries on heights and the theory of Shimura varieties. \Cref{sec:end-atyp} states the main statistical theorem. To the best of our knowledge, this is the first instance of a statistical result of Zilber-Pink-type. \Cref{appendix2} proves the generalization of Masser--W\"ustholz. \Cref{sec:height} proves our height bound for Hecke correspondences. In \Cref{sec:arithcount} and \Cref{sec:geomcount}, we complete the proof of our statistical result by proving the two counts, one arithmetic and sub-polynomial, the other largely geometric and polynomial. We conclude the paper with a selection of corollaries of our main result applied to certain moduli spaces; see \Cref{moregeomaplications}.

\subsection{Acknowledgments}

Part of this work was carried out while the authors
were visiting the Institute for Advanced Study in
Princeton. They thank the Institute for its hospitality
and excellent working conditions. The first G.B. and
D.U. gratefully acknowledge support from the Ambrose
Monell Foundation and the Giorgio and Elena Petronio
Fellowship Fund; the second G.B. acknowledges support
from the Marvin V. and Beverly J. Mielke Endowed Fund
and the Infosys Member Fund.

The first G.B. was partially supported by the
ANR-HoLoDiRibey grant of the Agence Nationale de la
Recherche. The second G.B. was supported by the
European Union (ERC, SharpOS, 101087910) and the
Israel Science Foundation (grant No.~2067/23).

The authors thank Ananth Shankar for
numerous insightful discussions, particularly
during the early stages of this work. In particular, he played an important role in shaping a first draft of the current strategy.

\subsection{AI disclosure}

This project began in late 2025. The authors formulated and drafted a proof of \Cref{teo:maincor} without significant AI involvement. As AI improved over the last year, we began asking ChatGPT questions arising from our initial draft. ChatGPT Astra is responsible for the results of Sections \ref{appendix2} and \ref{sec:height}, which allowed us to generalize our arguments and prove \Cref{teo:main}. In these sections, we have only contributed to the exposition. Sections \ref{sec:arithcount}, \ref{sec:geomcount} and \ref{moregeomaplications} are due to the authors. We acknowledge the use of ChatGPT for technical assistance, for checking our arguments, and for creating Figure \ref{figLabel}.

\section{Preliminaries}\label{sec:prel}

\subsection{Places and completions}

For a number field $K$, we denote by $\Sigma_K$ the set of places of $K$. For $v\in\Sigma_K$, we denote by $K_v$ the completion of $K$ with respect to $v$ and by $|\cdot|_v$ the absolute value extending the standard absolute value on $\bQ_{p(v)}$, where $p(v)$ denotes the place of $\bQ$ beneath $v$.

\subsection{Varieties}
For an algebraic variety $V$ over a field $K$ and an extension $L/K$, we write $V_L$ for the base change of $V$ to $L$. When $K\subset\bC$, we denote by $V^{\rm an}$ the associated complex analytic variety. For a quasiprojective variety $V\subset\bP^n$ we define $\deg(V)$ to be the degree of its Zariski closure $\overline{V}$ in $\bP^n$.

\subsection{Heights}\label{subsec:height}

For any projective space $\bP^n$ we will denote by $h$ its logarithmic $\ell^2$-height; that is, $\log H_2$ with $H_2$ defined as in \cite[(2.1)]{Widmer}. 

For an irreducible closed subvariety $V$ of $\bP^n$ defined over $\Qbar$, we define its Chow height $h_{\rm Ch}(V)$ as in Philippon \cite{Philippon:heights}. Loosely speaking, this is defined as follows: 
let $F_V$ denote a Chow form for $V$; this is an irreducible multihomogeneous polynomial encoding exactly which collections of $\dim V+1$ hyperplanes have a common point on $V$; the Chow height of $V$ is a normalized logarithmic height of $F_V$ (plus a correction term involving $\deg V$); at finite places, this height uses the maximum absolute value of the coefficients; at archimedean places, it uses a spherical integral. 

The Chow height satisfies the following arithmetic Bézout theorem:

\begin{theorem}\label{arithbez}Let $X$ and $Y$ be irreducible closed subvarieties of $\mathbb{P}^n$ defined over $\overline{\mathbb{Q}}$. If $Z_1,\ldots,Z_m$ are the irreducible components of $X\cap Y$ then
\[
\sum_{i=1}^m h_{\rm Ch}(Z_i) \le \deg(X)h_{\rm Ch}(Y) + \deg(Y)h_{\rm Ch}(X) + 3n^2 \deg(X)\deg(Y).
\]

\end{theorem}
\begin{proof}
    See \cite[Theorem 3]{Philippon:heights}. See also \cite[Section 2]{Habegger:tori}.
\end{proof}

Note that, for a point $p\in\bP^n(\Qbar)$, we have $h_{\rm Ch}(p)=h(p)$ \cite[p.13]{BHM:teichmuller}. For an irreducible quasiprojective variety $V\subset\bP^n$ defined over $\Qbar$ we define $h_{\rm Ch}(V):=h_{\rm Ch}(\overline{V})$. 

\subsection{Masser--W\"ustholz}

For an abelian variety $A$ defined over a number field, we denote by $\End(A)$ its geometric endomorphism ring; by $\End(A)^0$ its endomorphism algebra; by $\disc(\End(A))$ the absolute value of the discriminant of $\End(A)$; by $h_F(A)$ its normalized stable Faltings height \cite[Definition 2.1]{Pazuki}.

\begin{theorem}\label{teo:MW-endo}
    Let $g\in\bN$. There exist $c,\delta>0$ depending only on $g$ such that, for any principally polarized abelian variety $A$ of dimension $g$ defined over a number field $K$, 
\[\disc(\End(A))\leq c\max\{[K:\bQ], h_F(A)\}^\delta.\]
\end{theorem} 

\begin{proof}
    This is an immediate corollary of the main theorem of \cite{MW:endo}. A derivation is given at \cite[p.16192]{QRTUI}. 
\end{proof}

\subsection{Shimura varieties}
For generalities on Shimura varieties we refer to \cite{daw:survey}. We will use the notion of a {\it Shimura datum component} \cite[2.B.]{ExCM}, by which we refer to a datum $(\gG,X)$, where $(\gG,\gX)$ is a Shimura datum and $X$ is a connected component of $\gX$ endowed with its structure of hermitian symmetric domain. This gives rise in the obvious way to the notion of a {\it Shimura subdatum component} $(\gM,X_\gM)$ of $(\gG,X)$ and we refer to subspaces $X_\gM$ as pre-special subvarieties of $X$.

For a Shimura datum component $(\gG,X)$, we denote by $\gG(\bQ)_+$ the subgroup of $\gG(\bQ)$ acting on $X$. We write $\check{X}$ for the compact dual of the hermitian symmetric domain $X$.

For a Shimura variety $S$ and any subvariety $V$ of $S$, we denote by $\langle V\rangle$ (resp. $\langle V\rangle_{\rm ws}$) the smallest special (resp. weakly special) subvariety of $S$ containing $V$. We denote by $\delta(V)$ the {\it defect} $\dim\langle V\rangle-\dim V$ of $V$.

\subsection{Hecke correspondences}

For any $g>0$, let $\gGSp_{2g}$ denote the corresponding general symplectic group. Let $\nu$ denote the symplectic character $\gGSp_{2g}\to\bG_m$ and let $\gGSp_{2g}(\bQ)^+$ denote the elements $\gamma\in\gGSp_{2g}(\bQ)$ satisfying $\nu(\gamma)>0$. For any $\gamma \in\gGSp_{2g}(\bQ)^+$ we denote by $f_\gamma$ the element $(1,\gamma)\in(\gGSp_{2g}(\bQ)^+)^2$ and by $T_\gamma$ the special subvariety of $\cA_g\times \cA_g$ associated with the Shimura subdatum component $(f_\gamma\Delta f^{-1}_\gamma,f_\gamma X_\Delta)$ of $(\gGSp_{2g}^2,\cH^2_g)$, where $\Delta\subset\gGSp^2_{2g}$ and $X_\Delta\subset \cH_g^2$ are the diagonals. Note that $T_\gamma$ is unchanged if we replace $\gamma$ with a scalar multiple. In particular, we may assume it to be {\it primitive} in $\gM_{2g}(\bZ)$.

These special subvarieties are known as {\it Hecke correspondences}. They are defined over a fixed number field \cite[Lemma 4.3]{OrrHecke}.

\section{Atypical intersections are rare}\label{sec:end-atyp}

Henceforth, we let $\cA_g$ denote  the moduli space of principally polarized abelian varieties of dimension $g>0$ with level $N\geq 3$ structure. It is a Shimura variety, defined by the Shimura datum component $(\gGSp_{2g},\cH_g)$, where $\cH_g$ denotes the Siegel upper half-space of genus $g$. In particular, $\cA_g$ is a quasi-projective variety, which is defined over $\bQ$. For $p\in\cA_g$, we denote by $A_p$ the associated abelian variety (well-defined up to isomorphism).

Let $f:\cX\to\cA_g$ denote the universal principally polarized abelian scheme and fix an embedding $\iota:\cA_g\rightarrow\bP^n$ for some $n\in\bN$ associated with a sufficiently high power of the Hodge line bundle \cite[p.351]{Fal83}. We identify $\cA_g$ with its image under this embedding. Via the Segre embedding 
\begin{displaymath}
    \bP^n\times\bP^n\to\bP^{(n+1)^2-1}
\end{displaymath}
we may also realize $\cA_g\times\cA_g$ as a quasi-projective variety, and, again, we identify $\cA_g\times\cA_g$ with its image.

Let $\bV:=R^1f^\an_*\bZ_{\cX}$ endowed with its structure of a polarized $\bZ$-variation of Hodge structures. Via the polarization $Q:\bV\otimes\bV\to\bZ$ we identify the dual $\bV^\vee$ of $\bV$ with $\bV$. We denote by $T(\bV)$ the set of $\bZ$-variations of Hodge structures of the form $T(\bV)_r:=\oplus_{a\leq r}\bV^{\otimes a}$ (repeated summands allowed) for any $r\in\bN$. For $t$ an element of one of these Hodge structures, we define the degree of $t$ to be the smallest $r$ such that $t\in T(\bV)_r$.

Let $V\subset\cA_g$ be a positive-dimensional irreducible subvariety defined over a number field and let 
$S:=\langle V\rangle$. Then $S$ is defined by a Shimura subdatum component $(\gG,X)$ of $(\gGSp_{2g},\cH_g)$, with $\gG$ the generic Mumford--Tate group on $X$, and there is a natural holomorphic map $\pi:X\to S$.

Suppose that $\gG^\ad$ is $\bQ$-simple---in particular, $S=\langle V\rangle_{\rm ws}$. This is the case, for example, if $\gG=\gGSp_{2g}$ (in other words, if $S=\cA_g$) or, more generally, if the generic endomorphism ring along $V$ is $\bZ$, as explained in \cite{2013arXiv1310.5236B}. Let $(\gM,X_\gM)$ be a strict Shimura subdatum component of $(\gG,X)$ and let $Z:=\pi(X_\gM)$. Suppose that
\begin{equation}\label{eq:comp-dim}
    \dim V+\dim X_\gM=\dim S
\end{equation}
(in other words, the intersection between $V$ and $Z:=\pi(X_\gM)$ is {\it just likely}). 

For any $\gamma\in\gG(\bQ)_+$ we denote by $Z_\gamma$ the projection to the second factor of $T_\gamma\,\cap\,(Z\times S)\subset S\times S$. These closed subvarieties of $S$ are sometimes referred to as the {\it Hecke translates} of $Z$. We have $\dim Z_\gamma=\dim Z$ and $\deg Z_\gamma\leq c_Z\deg T_\gamma$ for some $c_Z>0$ independent of $\gamma$.
With N. Khelifa, the fourth-named author has proven that the set
\[\{p\in V(\bC):\gMT(p)\subset \gamma\gM \gamma^{-1}\text{ for some }\gamma \in\gG(\bQ)\}\]
is dense in $V^\an$ \cite[Theorem 3.5]{KU:density} (here is where (\ref{eq:comp-dim}) and the assumption that $\gG^\ad$ is $\bQ$-simple are used). (Of course, the Mumford--Tate group $\gMT(p)$ of $p$ is defined only up to conjugation by $\gG(\bZ):=\gG(\bQ)\cap\gGSp_{2g}(\bZ)$, but the set above is nonetheless well-defined.) In fact, the proof of \cite[Theorem 3.5(i), §4.3]{KU:density}, applied to \((\mathbf M,X_{\mathbf M})\), shows that
\begin{align*}
    {\rm HL}(V,Z):&=\{p\in V(\bC):p\in Z_\gamma\text{ for some }\gamma \in\gG(\bQ)_+\}\\
&=\bigcup_{\gamma \in\gG(\bQ)_+}V\cap Z_\gamma
\end{align*}
is dense in $V^\an$.

By \cite[Theorem 7.2, Corollary 7.6]{DR18} (the former a corollary of the geometric Zilber--Pink conjecture \cite[Proposition 6.3]{DR18}), the union $V^{\rm anom}$ of the positive-dimensional subvarieties $W$ of $V$ satisfying
\[\dim W>\dim V+\dim\langle W\rangle_{\rm ws}-\dim S\]
is a proper Zariski closed subset of $V$. (It is sometimes referred to as the {\it anomalous locus} of $V$.) For any $\gamma \in\gG(\bQ)_+$ and any positive-dimensional component $W$ of $V\cap Z_\gamma$, we have
\[\dim V+\dim\langle W\rangle_{\rm ws}-\dim S\leq\dim V+\dim Z_\gamma-\dim S=0<\dim W\]
and so $W\subset V^{\rm anom}$. Thus, the complement
\[{\rm HL}(V,Z)_0:={\rm HL}(V,Z)\setminus V^{\rm anom}\] 
is a countable collection of points which is dense in $V^{\rm an}$. On the other hand, the full Zilber--Pink conjecture (see \cite[Conjecture 3.4]{DR18}) predicts that 
\[{\rm HL}(V,Z)^{\rm atyp}_{0}:=\{p\in {\rm HL}(V,Z)_0:\dim \langle p\rangle<\dim Z\}\]
is finite. Indeed, for any $p\in {\rm HL}(V,Z)^{\rm atyp}_{0}$ we can choose an optimal subvariety \cite[Definition 3.2]{DR18} $W$ of $V$ containing $p$ satisfying 
\[\delta(W)=\dim\langle W\rangle-\dim W\leq\delta(p)=\dim\langle p\rangle<\dim S-\dim V.\] 
If $W$ is positive-dimensional, it (and hence $p$) is contained in $V^{\rm anom}$, which is a contradiction. Hence, $p$ is optimal.

At the time of writing, however, the Zilber--Pink conjecture seems beyond current techniques. Nonetheless, we are able to prove a statistical replacement. In order to formulate it, for $D\in\mathbb{N}$, we define
\begin{align*}
    {\rm HL}(V,Z)_D&:=\{p\in\HL(V,Z)_0:p\in Z_\gamma\text{ with }\deg T_\gamma\leq D\}\\
    &=\bigcup_{\deg T_\gamma\leq D}(V\cap Z_\gamma)\setminus V^{\rm anom}
\end{align*}
(which, by \cite[Corollary 1.10]{Urb:strong}, is a finite union)
and
\[{\rm HL}(V,Z)^{\rm atyp}_D:=\HL(V,Z)_D\cap{\rm HL}(V,Z)_0^{\rm atyp}.\]
Our main result is then as follows.

\begin{theorem}\label{teo:main}
     For every nonempty analytic open subset $\Omega\subset V(\bC)$, we have
   \begin{equation}\label{eq3.2}
       \frac{\#({\rm HL}(V,Z)_D^{\rm atyp}\cap \Omega )}{\#({\rm HL}(V,Z)_D\cap \Omega)}\to 0,\ \text{ as }D\to\infty,
   \end{equation}
   (where we consider only $D\gg 0$ such that the denominator is positive).
    In other words, varying over the intersections $V\cap\Omega \cap  Z_\gamma$ in the complement of the anomalous locus, the proportion of points with extra Hodge cycles tends to zero as $D\to\infty$.
\end{theorem}\label{conjmt}

The above has an interesting corollary regarding the presence of extra endomorphisms. In order to formulate this, for $D\in\bN$, we define the subset
\[{\rm HL}(V,Z)_D^{\rm ext-end}:=\{p\in\HL(V,Z)_D:p\in Z_\gamma\text{ with }E_{Z_\gamma}\subsetneq\End(A_p)^0\}\]
of ${\rm HL}(V,Z)_D^{\rm atyp}$, where $E_{Z_\gamma}$ denotes the endomorphism algebra of a generic abelian variety on ${Z_\gamma}$. (Notice that $Z_\gamma$ might be reducible but, by construction, the generic endomorphism algebra is the same over each irreducible component.) We recall that, for $p \in Z_\gamma$, the classical theory of specialization of endomorphisms of abelian schemes gives a canonical injection $E_{Z_\gamma}\subseteq\End(A_p)^0$. In this notation, the aforementioned corollary takes the following form.

\begin{corollary}\label{teo:maincor}
  For every nonempty analytic open subset $\Omega\subset V(\bC)$, we have
 \begin{equation}
        \frac{\# ({\rm HL}(V,Z)_D^{\rm ext-end}\cap \Omega)}{\#{(\rm HL}(V,Z)_D \cap \Omega)}\to 0,\ \text{ as }D\to\infty.
    \end{equation}
    In other words, varying over the intersections $V\cap \Omega \cap Z_\gamma$ in the complement of the anomalous locus, the proportion of points with extra endomorphisms tends to zero as $D\to\infty$.  
\end{corollary}

\begin{remark}\label{numberfield}
As observed above, the full Zilber--Pink conjecture for $V$ implies
that $\mathrm{HL}(V,Z)_0^{\mathrm{atyp}}$ is finite, irrespective of
the field of definition of $V$. This is stronger than \eqref{eq3.2}. Suppose now that $V$ is not defined over $\overline{\mathbb Q}$.
Since $V$ is Hodge generic in $S$ and $\gG^{\mathrm{ad}}$ is
$\mathbb Q$-simple, \cite[Theorem~A.2]{zbMATH08209914} shows that
$\mathrm{HL}(V,Z)_0^{\mathrm{atyp}}$ is not Zariski dense in $V$.
Thus, there is a dense Zariski-open subset $U\subset V$ such that
every point of $U\cap\mathrm{HL}(V,Z)_0$ has the expected
Mumford--Tate group. These points are analytically dense in $V$,
since $\mathrm{HL}(V,Z)_0$ is. If $V$ is a curve, the complement
$V\setminus U$ is finite, so \eqref{eq3.2} follows as well. 
\end{remark}

As outlined in \Cref{sec:strategy}, the strategy of the proof of the above theorem is to compare two counts. The arithmetic count is related to the Pila-Zannier strategy. In order to carry it out, we need two additional inputs: a generalisation of Masser--W\"ustholz (\Cref{teo:MW-endo}) to arbitrary integral Hodge tensors, and a height bound for Hecke correspondences. We obtain these inputs in Sections \ref{appendix2} and \ref{sec:height}. These can be read independently and we hope they will be of independent interest.

\section{Masser--W\"ustholz for integral Hodge tensors}\label{appendix2}

Let $V$ be a polarizable $\bQ$-Hodge structure of weight $-1$ and let $m\geq 1$. For $i=1,\dots, m$, let $a_i,b_i,c_i \in \bN$ satisfy $-a_i+b_i-2c_i=0$. We obtain a polarizable $\bQ$-Hodge structure via the (finite) \emph{tensor construction}
\begin{equation}\label{tensor}
    W(V)= \bigoplus_{i = 1, \dots, m} V^{\otimes a_i} \otimes (V^{\vee})^{\otimes b_i}\otimes \bQ(c_i),
\end{equation}
where $\bQ(c_i)$ denotes the usual Tate twist. 

Let $A$ be a $g$-dimensional abelian variety over $\bC$ and let $\mathbf{G}=\gMT(A)$ denote its Mumford Tate group. Consider the polarizable Hodge structures
\begin{displaymath}
    \Lambda = H_1(A(\bC),\bZ) \subset V=H_1(A(\bC),\bQ). 
\end{displaymath}
Applying the tensor construction $W$ of \eqref{tensor}, we obtain $W(V)$, which contains the analogously defined $W(\Lambda)$. To ease the notation, we write $
    W_\bZ:=W(\Lambda)\subset W_\bQ=W(V).$
In $W_\bQ$ we have a natural subspace given by the Hodge tensors:
\begin{displaymath}
   \Hdg_{\bQ} :=\Hdg_{W,\bQ}:= W_\bQ\cap (W_{\bC})^{0,0}= (W_\bQ)^\mathbf{G}.
\end{displaymath}
The main result of this section, whose proof was obtained using ChatGPT Astra Ultra, is a generalization of the famous Masser--W\"ustholz theorem \cite{MW:endo,zbMATH00847746} bounding the discriminant of the lattice 
\begin{displaymath}
    \Hdg_\bZ:= \Hdg_{W,\bZ}:= \Hdg_{\bQ} \cap W_\bZ
\end{displaymath}
of integral Hodge tensors. If $A$ is principally polarized, then $\Hdg_{\bZ}$ is naturally equipped with the induced `tensor polarization' which we denote by $Q_W$.

\begin{theorem}\label{mainMWcor}
    Fix $g$ and a finite tensor construction $W$ as above. There exist $c,\delta >0$ depending only on $g$ and $W$ such that, for any principally polarized abelian variety $A$ of dimension $g$ defined over a number field $K$ (and every embedding of $K$ into $\bC$),
    \begin{equation}\label{eqMWcor}
      \operatorname{disc}_{Q_W}(\Hdg_\bZ) \leq c\max\{[K:\bQ], h_F(A)\}^\delta.
    \end{equation}
\end{theorem}
Above, $\operatorname{disc}_{Q_W}(\Hdg_\bZ)$ denotes the absolute value of the discriminant of the lattice $\Hdg_\bZ$, which by definition is the absolute value of the determinant of the Gram matrix associated with the symmetric bilinear form $Q_W$ and a basis of $\Hdg_\bZ$.
\begin{remark}
    For $W(V)=V\otimes V^\vee=\End(V)$, the integral Hodge lattice is
$\End(A_{\overline K})$ and $Q_W$ restricts to the Rosati trace pairing.
The theorem in that case, therefore, takes the form of the classical
Masser--W\"ustholz endomorphism estimate. In general, $\Hdg_\bZ$ contains the image along the cycle class map of the algebraic cycles on a suitable power of $A$. The Hodge conjecture predicts that the \emph{algebraic Hodge tensors} have finite index in $\Hdg_\bZ$.
\end{remark}

\begin{remark}\label{rmkMW}
    The classical Masser--W\"ustholz estimates play an important role in many strategies for special cases of the Zilber-Pink conjecture. We hope this generalized version can have similar applications when considering unlikely intersections against non-PEL type special subvarieties. The application presented in this paper is a first instance of this.
\end{remark}

\subsection{A reduction}

Fix a tensor construction $W$ of weight zero, as above. Since we work with polarizable Hodge structures (and the Mumford--Tate group is therefore reductive), we have a natural decomposition:
\begin{equation}\label{dec1}
      W_\bQ=\Hdg_\bQ \oplus N_\bQ, 
\end{equation}
with $N_\bQ$ the sum of all non-trivial simple $\mathbf{G}$-submodules of $W_\bQ$. 

\begin{definition}\label{defcanonicalproj}
   We refer to the unique $\mathbf{G}$-equivariant endomorphism 
\begin{displaymath}
    P_A: W_\bQ \to W_\bQ
\end{displaymath}
which projects onto $\operatorname{Hdg}_\bQ$ (i.e. $P_A\circ P_A=P_A$ and $\Im(P_A)=\Hdg_\bQ$) the \emph{canonical invariant projector}\footnote{The same projector is also sometimes called a \emph{Reynolds operator}, cf. \cite[Def. 2.9]{zbMATH05046156}. This canonical projector appears also in \cite[Sec. 7]{zbMATH08109694}, which uses Masser-Wustholz to bound the heights of Hodge-theoretic idempotents in a way similar to the arguments of this section. }. 
\end{definition} 

Since every Hodge endomorphism preserves \eqref{dec1}, $P_A$ is a central idempotent in the ring of endomorphisms of the Hodge structure $W_\bQ$.

We will show that, to prove \Cref{mainMWcor}, it suffices to bound the least common denominator 
\begin{equation}
    \operatorname{den}(P_A)=\min \{m >0 :  m\cdot P_A(W_\bZ )\subset W_\bZ\},
\end{equation}
of (the matrix entries of) $P_A$.
 
\begin{theorem}\label{higherMW}
    Fix $g$ and a finite tensor construction $W$ as above. There exist $c,\delta >0$ such that, for any principally polarized abelian variety $A$ of dimension $g$ defined over a number field $K$ (and any embedding of $K$ into $\bC$),
    \begin{equation}
        \operatorname{den}(P_A) \leq c\max\{[K:\bQ], h_F(A)\}^\delta.
    \end{equation}
\end{theorem}

\begin{lemma}
    \Cref{higherMW} implies \Cref{mainMWcor}.
\end{lemma}
\begin{proof}
Write $L_A:=\Hdg_\bZ\subset \Hdg_\bQ$ for the lattice of integral Hodge tensors. It is a primitive sublattice of $W_\bZ$. To establish \eqref{eqMWcor}, we will show that
\begin{displaymath}
   \operatorname{disc}_{Q_W}(L_A)  \leq  \operatorname{den}(P_A)^{rk L_A}.
\end{displaymath}

To that end, let $L_A^*=\{x\in \Hdg_{\bQ}: Q_W(x,L_A)\subset \bZ \}$ be the dual of $L_A$. We claim that $L^*_A\subset P_A(W_\bZ)$. Indeed, for any $x\in L^*_A$, the functional
\[L_A\to\bZ:\ l\mapsto Q_W(x,l)\]
extends to an integral functional on $W_\bZ$ by primitivity. By unimodularity, this extension is of the form
\[W_\bZ\to\bZ:\ w\to Q_W(y,w)\]
for some $y\in W_\bZ$. Since $P_A$ is self-adjoint, 
\[Q_W(P_A(y),l)=Q_W(y,P_A(l))=Q_W(y,l)=Q_W(x,l)\]
for all $l\in L_A$. It follows that $P_A(y)=x$, which proves the claim.

Now,
\[\operatorname{den}(P_A) \cdot L^*_A\subset\operatorname{den}(P_A) \cdot P_A(W_\bZ)\subset W_\bZ\cap\Hdg_{\bQ}=L_A\]
and so
\begin{equation*}
    \disc_{Q_W}(L_A)=[L_A^*:L_A] \leq [L^*_A:\operatorname{den}(P_A)\cdot L^*_A]=\operatorname{den}(P_A)^{rk L_A}.
\end{equation*}
\end{proof}

Thus, the remainder of this section is devoted to the proof of \Cref{higherMW}.

\subsection{Proof of \Cref{higherMW}}

We start with a lemma that yields a uniform $B$ and, for each prime $\ell$, an $\ell$-adic lattice $N$ such that $B\cdot P_A$ is integral on $W(N)$ (our tensor construction $W$ applied to $N$).

\begin{lemma}\label{weak4.1}
    Fix $g$ and $W$ as above. There exists an integer $B:=B(g,W)$ with the following property. For every $g$-dimensional principally polarized abelian variety $A$, every prime $\ell$, and every compact subgroup  $\Gamma \subset\gMT(A)(\bQ_\ell)$, there exist
       \begin{enumerate}
           \item a finite extension $L/\bQ_\ell$, and
           \item a $\Gamma$-stable full $\mathcal{O}_L$-lattice $N \subset H_1(A,\bQ)\otimes L$
       \end{enumerate}  
       such that 
       \begin{equation}
           B \cdot P_A (W(N))\subset W(N).
       \end{equation}
\end{lemma}

In order to prove the \Cref{weak4.1}, we will need the following well-known result.

\begin{lemma}\label{lem:compact-integral}
Let $F$ be a non-archimedean local field and let $\gH$ be
a split connected reductive group over $F$ with a split
reductive model $\mathcal H$ over the ring of integers $\mathcal O_F$.
For every compact subgroup $C\subset\gH(F)$, there exist
a finite extension $F'/F$ and an element $h\in\gH(F')$
such that
\[
hCh^{-1}\subseteq \mathcal H(\mathcal O_{F'}).
\]
\end{lemma}

\begin{proof}
The proof is very similar to that of \cite[Proposition 8]{serre:embeddings} and uses the theory of Bruhat-Tits buildings \cite{zbMATH03401076}.

Consider the enlarged Bruhat--Tits building $\cB$ of $\gH$ (that is the product of the reduced building $\cB^{\rm red}$, associated with $\gH^{\rm ad}$, and $X_*(\gZ)\otimes_\bZ\bR$, with $\gZ$ denoting the maximal split central torus of $\gH$).
Since $C$ is compact, it fixes a point $p\in\cB$. Moreover, we may
choose $p$ to be rational in the (enlarged) apartment in which it sits: in $\cB^{\rm red}$
we may take the barycentre of a facet stabilized (setwise) by $C$,
whereas the compactness of $C$ implies that its translation action on $X_*(\gZ)\otimes_\bZ\bR$ is trivial.

After conjugating by an element of $\gH(F)$, we may assume
that $p$ lies in the (standard) apartment $\cA=X_*(\gT)\otimes_\bZ\bR$ associated
with the generic fiber $\gT$ of a split maximal torus of $\cH$ (whose origin is therefore the hyperspecial point determined by $\cH$). Since conjugation by $\gH(F)$ preserves rational points, $p$ belongs to
$X_*(\gT)\otimes_{\mathbb Z}\mathbb Q$.

Choose a finite totally ramified extension $F'/F$ of degree $d:=[F':F]$. Let $\cB'$ denote the (enlarged) building of $\gH_{F'}$ and let $\cA'$ be the apartment associated with $\gT_{F'}$. We have an $\gH(F)$-equivariant embedding $\cB\to\cB'$, which induces an isomorphism $\cA\to\cA'$ given by $x\to d\cdot x$. Thus, for $d$ sufficiently divisible, $p$ is sent to an integral point $p'\in\cA'$ which can then be translated to the origin by an element of $\gT(F')$. 
By construction, the stabilizer of this origin in $\gH(F')$ is the hyperspecial subgroup
$\mathcal H(\mathcal O_{F'})$. The claimed conjugation is immediate.
\end{proof}

\begin{proof}[Proof of Lemma \ref{weak4.1}]
Put $V=H_1(A,\mathbb Q)$ and $\gM=\gMT(A)$, and denote by
$\chi:M\to\mathbb G_m$ the symplectic similitude character.
By \cite[Theorem 4.14 and Proposition 4.15]{Voisin:Hodge},
applied to the universal abelian scheme over $\mathcal A_g$, the pairs $(M,V)$
belong to finitely many geometric isomorphism classes.
Since $M$ is connected and $\operatorname{det}_{V}=\chi^g$ (where $\operatorname{det}_{V} : \gGL_{2g} \to \mathbb{G}_{m}$ is the determinant character), the character $\chi$ is uniquely determined by the representation. Thus the triples $(\gM,V,\chi)$ belong to finitely many geometric isomorphism classes.

Choose representatives
\[
(\gM_i,V_i,\chi_i),\qquad 1\leq i\leq r,
\]
defined over $\mathbb Q$, such that each $\gM_i$ is split
connected reductive. We equip each $\gM_i$ with a split
reductive model $\mathcal M_i/\mathbb Z$ and choose a full
lattice $\Lambda_i\subset V_i$ stable under
$\mathcal M_i$ (as representations of algebraic group schemes).
Let $P_i$ denote the canonical $\gM_i$-equivariant projector
from $W(V_i)$ onto its invariant subspace. Since there are
only finitely many reference triples, we may choose an integer $B\geq 1$, depending only on $g$ and $W$, such that
\[
BP_i(W(\Lambda_i))\subseteq W(\Lambda_i)
\]
for every $i$.

Now fix $A$, $\ell$ and a compact subgroup
$\Gamma\subset \gM(\mathbb Q_\ell)$ as in the statement of the lemma.
After passing to a finite extension $F/\mathbb Q_\ell$,
there exist an index $i$ and an isomorphism
$f:V\otimes F\to V_i\otimes F$ identifying the triples
$(\gM,V,\chi)_F$ and $(\gM_i,V_i,\chi_i)_F$ (where the subscript $F$ denotes base-change).
By the canonical characterization of the invariant
projector, the induced isomorphism $f_W$ on tensor spaces satisfies
\[
f_W(P_A\otimes F)f_W^{-1}=P_i\otimes F.
\]
The subgroup $f\Gamma f^{-1}\subset \gM_i(F)$ is compact.

By Lemma \ref{lem:compact-integral}, after a further finite
extension $L/F$, there exists $h\in \gM_i(L)$ such that
\[
h(f\Gamma f^{-1})h^{-1}
\subseteq\mathcal M_i(\mathcal O_L)
\]
and we set
\[
N=(hf)^{-1}(\Lambda_i\otimes_{\mathbb Z}\mathcal O_L).
\]
Then $N$ is a full $\mathcal O_L$-lattice in $V\otimes L$
and is stable under $\Gamma$.

Since $P_i$ is $\gM_i$-equivariant, it commutes with $W(h)$.
Consequently,
\[
(hf)_W(P_A\otimes L)(hf)_W^{-1}=P_i\otimes L.
\]
Furthermore,
\[
(hf)_W(W(N))
=W(\Lambda_i\otimes_{\mathbb Z}\mathcal O_L).
\]
The integrality of $BP_i$ on the latter lattice therefore
gives
\[
BP_A(W(N))\subseteq W(N),
\]
as required. 
\end{proof}

\begin{proof}[Proof of \Cref{higherMW}]
   Let $A$ and $K$ be as in the statement of the theorem. Let $\ell$ be a prime and write $T_\ell A$ for the $\ell$-adic Tate module of $A$. Define
$V_\ell A:=T_\ell A\otimes\bQ_\ell$ and let $\rho_\ell$ be the associated Galois
representation, with algebraic
monodromy group $H_\ell$. 

The \emph{connected-monodromy field}
$K_A^{\rm conn}$ is the fixed field of
\[
 \rho_\ell^{-1}\bigl(H_\ell^\circ(\bQ_\ell)\bigr)
       \subset\Gal(\overline K/K).
\]
Serre \cite[133]{zbMATH01356111} famously proved that $K^{\rm conn}_A$ is independent of $\ell$ and defines all geometric endomorphisms
of $A$ \cite[\S2.2, Propositions 2.1 and 2.3(iv)]{Zywina}.
By \cite[Proposition 2.1(ii)]{Zywina}, there exists $d_g\in\bN$ depending only on $g$ such that
\[[K_A^{\rm conn}:K]\le d_g.\]
We replace $K$ with $K_A^{\rm conn}$. Note that the stable Faltings height is unchanged. Let $N$ and $L$ be as in \Cref{weak4.1}. If necessary, enlarge $L$ so that it splits $\End(A)\otimes \bQ_\ell$. 
     \begin{lemma}\label{keylemma}
         There exist $c,\delta >0$ independent of $A$ such that the following holds:
         
         There exists an integer $q \leq c\max\{[K:\bQ], h_F(A)\}^\delta$ independent of $\ell$ and $e:=e_\ell \in (\End(A)\otimes L )^\times$ such that 
         \begin{equation}
             q \cdot e \cdot ((T_\ell A) \otimes \mathcal{O}_L)\subset N \subset e \cdot ((T_\ell A) \otimes \mathcal{O}_L).
         \end{equation}
     \end{lemma}

We will prove \Cref{keylemma} in the next section. Assuming \Cref{keylemma}, we conclude the proof of \Cref{higherMW} as follows.

Observe that, for any $L/\bQ_\ell$ and any $c \in(\End(A)\otimes L)^{\times}$, we obtain an $\gM(L)$-equivariant automorphism 
\begin{equation}\label{naturality}
     W(e): W(V)\otimes L \to W(V)\otimes L \text{  such that } P_A W(e)=W (e) P_A.
\end{equation}
Now, by \Cref{weak4.1}, we know that $B\cdot  P_A$ preserves $W(N)$. Therefore, by \Cref{keylemma}, $B \cdot q^f \cdot P_A$ preserves $W(e \cdot ((T_\ell A) \otimes \mathcal{O}_L))$, where $f$ is an explicit constant depending only on the tensor construction. By \eqref{naturality}, therefore, $Bq^fP_A$  also preserves $W(((T_\ell A) \otimes \mathcal{O}_L))$. However, the matrix representing $Bq^fP_A$ has coefficients in $\mathcal{O}_L \cap \bQ_\ell =\bZ_\ell$, so $Bq^fP_A$ preserves $W(T_\ell A)$. Since $Bq^f$ is independent of $\ell$, this finishes the proof.
\end{proof}

\subsubsection{Proof of \Cref{keylemma}} Let $\Gamma_\ell\subset\gM(\bQ_l)$ denote the image of $\rho_\ell$ and write
\begin{equation}
    R:=\bZ_\ell [\Gamma_\ell] \subset S:= \End_{\End(A)\otimes \bZ_\ell} (T_\ell A)=
\end{equation}
\begin{displaymath}
    = \{s \in \End_{\bZ_\ell} (T_\ell (A)): s \circ e = e \circ s ,\forall e \in \End (A)\otimes \bZ_\ell \}.
\end{displaymath}
We will prove \Cref{keylemma} in two steps. First we obtain the reverse inclusion $\beta S \subset R$ for a uniform $\beta$.

\begin{lemma}\label{lem:beta}
    There exist $c,\delta>0$ such that, for every $g$-dimensional principally polarized abelian variety $A$ over a number field $K$ such that $\End_K(A)=\End(A)$, the following holds: there exists $\beta:=\beta(A,K) \leq c\max\{[K:\bQ], h_F(A)\}^\delta$ such that, for all primes $\ell$, in the notation above,
    \begin{equation}
    \beta \cdot S \subset R.  
    \end{equation}
    \end{lemma}
    
\begin{remark}\label{rmkRY}
    In \cite[Theorem 4.7]{zbMATH08054051} one can find a similar \emph{qualitative} statement (deduced in fact from \cite{zbMATH00786585}). The difference with ours is the polynomial bound for $\beta$, particularly as the field degree varies. We will come back to this in \Cref{comparisionRY}.
\end{remark}
    
\begin{proof}[Proof of \Cref{lem:beta}]
We will find $\beta $ bounded as above such that
\begin{displaymath}
    \beta S \subset R + \ell^m\End_{\bZ_\ell} (T_\ell A)
\end{displaymath}
for every $m\in\bN$. Taking the intersection over all $m$ will then yield the claim. Indeed, every submodule of a finite rank free $\bZ_l$-module is closed, so $R$ is equal to the intersection of the neighborhoods $R + \ell^m\End_{\bZ_\ell} (T_\ell A)$ for $m\in\bN$.

To that end, for any $m\in\bN$, consider 
\begin{displaymath}
    G_m:= (R+ \ell ^m \End_{\bZ_\ell} (T_\ell A)) / \ell ^m \End_{\bZ_\ell} (T_\ell A),
\end{displaymath}
which we view as a Galois stable subgroup of $A^{2g}[\ell ^m]$ after fixing an identification of $\End_{\bZ_\ell} (T_\ell A)$ with $T_\ell(A)^{2g}$ by fixing a basis $\{e_1,\ldots,e_{2g}\}$ of $T_\ell(A)$ and mapping $\alpha\in\End_{\bZ_\ell} (T_\ell A)$ to $(\alpha e_1,\ldots,\alpha e_{2g})$. We claim that there exists
\[\beta \ll \max\{[K:\bQ], h_F(A)\}^\delta\]
and $\phi_m \in M_{2g}(\End_K(A))$ such that $G_m \subset \ker_{l^m}\phi_m:=\ker \phi_m \cap A^{2g}[\ell^m]$ and 
\begin{displaymath}
    [\ker_{l^m}\phi_m : G_m] \mid  \beta.
\end{displaymath}

Assume the claim. Since $1\in R$, the image of $\phi_m(e_1,\ldots,e_{2g})$ in $A^{2g}[l^m]$ is zero. 
Moreover, the diagonal action of $S$ on $T_\ell(A)^{2g}$ commutes with $\phi_m$, so the image of $\phi_m(se_1,\ldots,se_{2g})$ in $A^{2g}[l^m]$ is zero for all $s\in S$. Therefore, the image of $S$ in $A^{2g}[l^m]$ is contained in $\ker_{l^m}\phi_m$. By the claim, we conclude that
\[\beta S\subset R+ \ell ^m \End_{\bZ_\ell} (T_\ell A) \]
as required.

Now we prove the claim. For an abelian variety $B/K$, a positive integer $n$ and a Galois-stable subgroup
$G\subset B[n]$, put
\[
 f_n(G)=\min_{\phi\in\End_K(B),\ G\subset\ker_n\phi}
             [\ker_n\phi:G],\qquad
 \ker_n\phi:=\ker\phi\cap B[n].
\]
By \cite[Lemmas 3.2--3.4, pp.~183--185]{Masser}, the maximum
$\kappa(B/K):=\max_{n,G}f_n(G)$ exists and satisfies
\[f_n(G)\mid \kappa(B/K)\text{ for all $n$, and }  \kappa(B/K)\ll\max\{[K:\bQ], h_F(B)\}^\delta.\]
Setting $\beta:=\kappa(A^{2g}/K)$, this concludes the proof, since $\dim A^{2g}=2g^2$ and $h_F(A^{2g})=2gh_F(A)$.
    \end{proof}

\begin{lemma}\label{lem:rigid}
Let $\ell$ be a prime, $V$ a finite-dimensional $\bQ_\ell$-vector space, $D\subset\End_{\bQ_\ell}(V)$ a semisimple algebra, $\Lambda\subset V$
a full $\bZ_\ell$-lattice, and $\mathcal E\subset D$ a full $\bZ_\ell$-order
preserving $\Lambda$. Set $S=\End_{\mathcal E}(\Lambda)$ and let
$\delta_\ell\ne0$ be the discriminant of $\mathcal E$ for
$(x,y)\mapsto\operatorname{Tr}_V(xy)$. Suppose that
\[
 R\subset S\quad\text{is a unital order and}\quad \beta S\subset R
\]
for some nonzero $\beta\in\bZ_\ell$.
For every finite extension $L/\bQ_\ell$ splitting $D$, and every
$R\otimes\mathcal O_L$-stable full lattice $N\subset V\otimes L$, there is
$c\in(D\otimes L)^\times$ such that
\begin{equation}\label{eq:comparison}
 (\beta\delta_\ell^2)c\Lambda_L\subset N\subset c\Lambda_L,
 \text{ where } \Lambda_L:=\Lambda\otimes\mathcal O_L.
\end{equation}
\end{lemma}

\begin{proof}
In this proof, a subscript $L$ denotes extension to $L$ for vector
spaces and to $\mathcal O_L$ for lattices and orders.
In particular, $\mathcal E_L:=\mathcal E\otimes_{\bZ_\ell}\mathcal O_L$.

As per the theory of modules over semisimple algebras, write $D_L=\prod_i\End_L(U_i)$ and
$V_L=\bigoplus_i U_i\otimes_L T_i$ (where the $U_i$ are simple $D_L$-modules and the $T_i$ are multiplicity spaces).

Choose an $\mathcal E_L$-stable lattice $Q_i\subset U_i$ (the image of
$\mathcal E_L$ applied to any lattice generates such a lattice).
Then
\[
 F:=\prod_i\End_{\mathcal O_L}(Q_i)
\]
is a product of matrix orders containing $\mathcal E_L$. Writing $\mathcal E_L^*$ for the trace-dual lattice gives
\begin{equation}\label{eq:dual}
 F\subset\mathcal E_L^\#\subset\delta_\ell^{-1}\mathcal E_L.
\end{equation}

Set $\Lambda^\#:=F\Lambda_L$. We claim that
\begin{equation}\label{eq:QoT}
    \Lambda^\#=\bigoplus_i Q_i\otimes_{\mathcal O_L}T_i^0
 \text{ and } S^\#:=\End_F(\Lambda^\#)
             =\prod_i 1_{U_i}\otimes\End_{\mathcal O_L}(T_i^0). 
\end{equation}
Indeed, consider the simple case: suppose that $U$ and $T$ are finite-dimensional $L$-vector spaces, $Q$ is a full $\cO_L$-sublattice of $U$ and $M$ is a full lattice in $U\otimes_L T$ stable under $\End_{\cO_L}(Q)\otimes 1_T$. We claim that $M=Q\otimes_{\cO_L}T^0$ for some full lattice $T^0$ of $T$. To see this, choose an $\cO_L$-basis $e_1,\ldots,e_n$ of $Q$ and let $E_{jk}$ denote the elementary matrices written in this basis. Define 
\[T^0:=\{t\in T:e_1\otimes t\in M\}.\]
We claim that $M$ consists precisely of the elements $\sum_{j=1}^n e_j\otimes t_j$ for $t_j\in T^0$. Indeed, suppose $\sum_{j=1}^n e_j\otimes t_j\in M$ for some $t_j\in T$: applying $E_{1j}\otimes 1_T$, we obtain $e_1\otimes t_j\in M$, hence, $t_j\in T^0$. On the other hand, if $t^\in T^0$, then $e_1\otimes t\in M$ and, applying $E_{j1}\otimes 1_T$ gives $e_j\otimes t\in M$. Equation (\ref{eq:QoT}) now follows immediately. 

Note that we also have
\[
 \Lambda_L\subset\Lambda^\#\subset\delta_\ell^{-1}\Lambda_L.
\]
Thus, an element of $\delta_\ell S^\#$ preserves $\Lambda_L$ and commutes with
$D_L$. Since formation of the integral centralizer commutes with flat base change
(it is the kernel of the linear commutation equations), we have
\[
 \delta_\ell S^\#\subset\End_{\cE_L}(\Lambda_L)= S_L
 \text{ and } \beta\delta_\ell S^\#\subset R_L.
\]

Now, $N^\#=S^\#N$ satisfies
$\beta\delta_\ell N^\#\subset N\subset N^\#$.
Applying an identical elementary matrix argument as before, we deduce
\[N^{\#}=\bigoplus_i Q_i'\otimes T_i^0\] 
for full lattices $Q_i'\subset U_i$.
Therefore, choose $a_i\in\gGL(U_i)$ taking $Q_i$ to $Q_i'$. If we define
$a:=(a_i)\in D_L^\times$, we have $N^\#=a\Lambda^\#$ and so
\[
 \beta\delta_\ell a\Lambda_L\subset N
       \subset\delta_\ell^{-1}a\Lambda_L.
\]
Taking $c=\delta_\ell^{-1}a$ proves \eqref{eq:comparison}.
\end{proof}

\begin{proof}[Proof of \Cref{keylemma}]
    We apply \Cref{lem:rigid}, with $V=V_{\ell}A$, $D=\End(A)\otimes\bQ_{\ell}$, $\Lambda=T_\ell A$,  $\mathcal{E}=\End(A)\otimes \bZ_\ell$, with $\beta$ afforded to us by \Cref{lem:beta}. We observe that $\delta_\ell$ coincides with the discriminant $\Delta$ of the trace form on $H_1(A,Q)$, hence is independent of $\ell$. The latter is bounded, up to a constant depending only on $g$, by $\disc(\End(A))$. Hence, by \Cref{teo:MW-endo}, $q=\beta\Delta^2$ satisfies the requirements of the lemma.
\end{proof}

\subsection{Comparison with the work of Richard-Yafaev on the Generalized André-Pink-Zannier conjecture}\label{comparisionRY}

In \cite{zbMATH07954182, zbMATH08054051}, Richard and Yafaev, among other things, prove the so called generalized André-Pink-Zannier conjecture, a special case of the Zilber-Pink conjecture. This generalizes the work of Orr \cite{zbMATH06479246} who relied on Masser--Wüstholz bounds. The first proof of \Cref{higherMW} produced by ChatGPT cited various results from \cite[Sections 5-8]{zbMATH08054051} and was later simplified and written in the language of abelian varieties rather than abstract group theory. Nevertheless, some intersections between our work and \emph{op. cit.} remain. Having realised this, we wish to record here how \Cref{lem:beta} (which was deduced from \cite[Lemmas 3.2--3.4, pp.~183--185]{Masser}) can be used to give a new and shorter proof of \cite[Theorem 5.1]{zbMATH08054051}.

As already alluded to in \Cref{rmkRY}, Richard and Yafaev use a similar input to \Cref{lem:beta}, via \cite[Theorem 4.7]{zbMATH08054051} (which is attributed to Faltings but deduced from \cite[Th. 1, Cor. 1, Th. 2]{zbMATH00786585}). They use this to show that points of $\mathcal{A}_g$ satisfy what they call the \emph{uniform integral Tate conjecture}, cf. Definition 2.3 and Corollary 4.11 in \emph{op. cit.}. So, in contrast to the approach of Orr, they do not use Masser--W\"ustholz estimates. 
Above, we used Masser's refinement to bound $\beta$. This implies a bound for their $M(A,K,d)$ of the form $\ll \max\{d [K:\bQ], h_F(A)\}^\delta$. They use this weaker version in the main result \cite[Theorem 5.1]{zbMATH08054051}, alongside norm estimates, a $p$-adic Kempf--Ness theorem, and other tools appearing in their Sections 6,7,8 and their appendices.

We recall the setting of \cite[Theorem 5.1]{zbMATH08054051}, specialized to the abelian case. Let $A$ be an abelian variety of dimension $g$ over a number field $F$.

Let 
$\gM=\gMT(A)$ and let $U\subset \gM(\Af)$ be the image of its adelic Galois
representation. Let $V$ be a $\bQ$-vector space and let $\gG\subset\gGL(V)$ be a (connected) reductive $\bQ$-group
containing $\gM$. Let $K\subset\gG(\Af)$ be a compact open subgroup
containing $U$. Set $W:=\gG/\gZ_\gG(\gM)$ (the space of conjugates of the inclusion morphism
$M\hookrightarrow G$) and, for $\varphi\in W(\Af)$, define $I(\varphi):=[\varphi(U):\varphi(U)\cap K]$.
Let $H_f(\varphi)$ denote the adelic height of $\varphi$, as in \cite{zbMATH08054051} (which turns out to be $\approx I(\varphi)$)
Then, Theorem 5.1 in \emph{op. cit.} proves that, uniformly in $\varphi$,
\[
 H_f(\varphi)\ll_{A,F,K} I(\varphi)^{\delta}.
\]

\begin{proof}[Sketch of the proof]
Put $U'=U\cap\varphi^{-1}(K)$ and $I=I(\varphi)$. The inverse image
of $U'$ under the adelic Galois representation defines a finite
extension $F'/F$ with $ [F':F]=[U:U']=I$.
Applying \Cref{lem:beta} over $F'$ and a simple calculation shows that, for the $\beta$ so obtained, $H_f(\varphi)\mid c_K\beta$ for some $c_K>0$.

It remains to bound $\beta$. The field degree is
$[F':\bQ]=I[F:\bQ]$, while the stable Faltings height satisfies
$h_F(A_{F'})=h_F(A)$. Hence,
\[
 H_f(\varphi)\le c_K\beta
 \le c_K C_g\max\{I[F:\bQ],h_F(A)\}^{\delta}.
\]
Since $I\ge1$, each entry
in the last maximum is at most $I X_A$, where $X_A:=\max\{[F:\bQ],h_F(A)\}$. Thus,
\[
 H_f(\varphi)\le c_K C_g \max\{[F:\bQ],h_F(A)\}^{\delta}\,I^{\delta}
 \ll_{A,F,K} I^{\delta}.
\]
Finally, $U\subset K_M:=K\cap\gM(\bA_f)$ gives
$I=I(\varphi)\le[\varphi(K_M):\varphi(K_M)\cap K]$, and
\cite[Theorem C.1]{zbMATH08054051} bounds the latter index
polynomially in $H_f(\varphi)$. This proves the 
polynomial equivalences.
\end{proof}

\section{Heights of Hecke correspondences}\label{sec:height}

Our main theorem in this section is an upper bound for the Chow height of $T_\gamma\subset\cA_g\times\cA_g$ in terms of its degree.

\begin{theorem}\label{teo:chow-height}
    There exists $c>0$ such that 
    \[h_{\rm Ch}(T_\gamma)\leq c\deg(T_\gamma)\log(\deg(T_\gamma))\]
    for any $\gamma \in\gGSp_{2g}(\bQ)^+$.
\end{theorem}

\begin{remark}
The above result is a generalization of other related height bounds due to Mahler \cite{zbMATH03424093}, Cohen \cite{zbMATH03859228}, and Kieffer \cite{Kieffer}, among others. A natural question is whether more general (polynomial) height bounds for arbitrary special subvarieties exist. These were recently announced by the second and third-named authors in the generality of variations of $\bZ$-Hodge structures and, indeed, would suffice for our purposes. We give the bound above for its intrinsic interest.
\end{remark}

We prove Theorem \ref{teo:chow-height} using several ingredients.  The strategy is as follows. First we find a Zariski dense set $\theta$ in $\mathcal{A}_g$ such that every algebraic point in $\theta$ has height $\ll  1$. Faltings' theorem on heights of isogenous abelian varieties allows us to deduce that a point $(A,A’)$ in $\theta\times\cA_g\cap T_\gamma$ has height $\ll 1 + \log \det(\gamma)=O(\log \deg (T_\gamma))$ on a Zariski open subset.
Finally, we prove a general claim about height, which is presumably well-known: if $X$ is a projective variety with a Zariski dense subset of points of height bounded by $B$, the Chow height of $X$ is $\ll(1+B)\deg (X)$. Combining the previous two observations, we get $h_{\rm Ch}(T_\gamma)\ll  \deg (T_\gamma) \log \deg (T_\gamma)$.

\begin{lemma}\label{lem:orr1}
    Let $\gamma\in\gGSp_{2g}(\bQ)_+\cap\gM_{2g}(\bZ)$. For any $(s_1,s_2)\in T_\gamma(\Qbar)$, there is an isogeny between the associated abelian varieties of degree $\det(\gamma)$.
\end{lemma}

\begin{proof}
    This is \cite[Lemma 4.2]{OrrHecke}.
\end{proof}

\begin{lemma}\label{lem:orr2}
    For any primitive $\gamma \in\gGSp_{2g}(\bQ)_+\cap\gM_{2g}(\bZ)$, we have $\nu(\gamma)\leq\deg T_\gamma$.
\end{lemma}

\begin{proof}
    By \cite[Lemma 4.4]{OrrHecke}, $\nu(\gamma)$ is bounded by the degree of the projection $T_\gamma\to\cA_g$ to the first factor of $\cA_g\times \cA_g$. The latter is bounded by $\deg T_\gamma$.
\end{proof}

\begin{lemma}\label{lem:open}
    There exists a dense open subset $U$ of $\cA_g$ and $c_U>0$ such that
    \[h(s_2)\leq c_U(h(s_1)+\log\deg(T_\gamma))\]
    for any primitive $\gamma \in\gGSp_{2g}(\bQ)_+\cap\gM_{2g}(\bZ)$ and $(s_1,s_2)\in T_\gamma(\Qbar)\cap [U\times U]$.
\end{lemma}
The proof of the lemma relies, via \cite{Kieffer}, on Faltings' computation of the change of Faltings height within an isogeny class, cf. \cite[Lemma 5]{Fal83}.  
\begin{proof}
    By Lemmas \ref{lem:orr1} and \ref{lem:orr2} and \cite[Corollary 5.10]{Kieffer}, the statement of the lemma holds with $h$ replaced by a so-called ``$j$-height'' given by modular functions. These modular functions give a birational model for $\cA_g$. Hence, after possibly shrinking $U$, standard height comparisons under birational maps yield the result for $h$ as claimed.
\end{proof}

\begin{lemma}\label{lem:small-ht}
    
    Let $Y$ be an irreducible projective variety defined over $\Qbar$ and let $h_\cB$ be the height on $Y$ defined by a very ample line bundle $\cB$. There exists $c_Y>0$ and a Zariski dense set $\theta_Y\subset Y(\Qbar)$ such that $h_\cB(x)\leq c_Y$ for all $x\in\theta_Y$. 
\end{lemma}

\begin{proof}
    Let $d:=\dim(Y)$. By projective Noether normalization, there exists a finite surjective morphism $f:Y\to\bP^d$ such that $f^*\cO_{\bP^d}(1)=\cB$ and
    \[h_\cB(x)-h(f(x))=O(1),\]
for all $x\in Y(\Qbar)$ (the implied constant is independent of $x$). 
Let $\Sigma\subset\bP^d(\Qbar)$ denote the Zariski dense subset of all points $[1:\zeta_1:\cdots:\zeta_d]$ with $\zeta_1,\ldots,\zeta_d$ roots of unity. We have $h(s)=\log(d+1)/2$ for all $s\in\Sigma$ and so $\theta_Y:=f^{-1}(\Sigma)$ satisfies the requirements of the lemma.
\end{proof}

\begin{theorem}\label{teo:Zhang}
Let $Y$ be a geometrically irreducible closed subvariety of $\bP^n$ defined over a number field $K$. If $\theta\subset Y(\Qbar)$ is a Zariski dense set of points of $h$-height at most $B$ then    
\[h_{\rm Ch}(Y)\leq B_Y\deg(Y),\]
    where $B_Y:=(\dim Y+1)(B+5\log(n+1)/2)$.
\end{theorem}

\begin{remark}
ChatGPT pointed out to us that \Cref{teo:Zhang} (in fact, slightly better) also follows from Zhang's work. Indeed, \cite[Theorem 5.2]{zbMATH00788744} in the normalization of \cite[(2.5)]{BHM:teichmuller} gives
\[\mu^{\rm ess}(Y)\leq h_{\rm Ch}(Y)\leq (\dim Y+1)\deg(Y)\mu^{\rm ess}(Y),\]
where $\mu^{\rm ess}(Y)\leq B$ is the so-called {\it essential minimum} of $Y$. 
This stronger result requires Arakelov theory. Below, we include an arguably simpler proof of the bound we need based on \cite{Philippon-Sombra}.
\end{remark}

\begin{proof}
The result is trivial for $\dim Y=0$, so we assume $\dim Y\geq 1$.

For any $x=(x_0,\ldots,x_n)\in\bA^{n+1}$ and $\alpha=(\alpha_0,\ldots,\alpha_n)$ a multi-index, let $x^\alpha:=x_0^{\alpha_0}\cdots x_n^{\alpha_n}$ as usual.
For $N\in\bN$ and $b:=b(N):=\binom{N+n}{N}$ the binomial, define 
\[v_N(x):=(x^\alpha)_\alpha\in\bA^{b}\] where the tuple varies over those $\alpha$ satisfying $|\alpha|:=\sum_i\alpha_i=N$. 

Let $S_N$ be the subspace of $K[X_0,\ldots,X_n]$ consisting of homogeneous polynomials of degree $N$. Let $I$ be the ideal of homogeneous polynomials vanishing on $Y$ and let $I_N:=I\cap S_N$. Let ${\rm Ann}(I_N)$ denote the subspace of the dual space $S_N^\vee$ vanishing on every element of $I_N$. Then ${\rm Ann}(I_N)\cong(S_N/I_N)^\vee$ and its $K$-linear dimension $d_N$ is equal to $H_Y(N)$, where $H_Y$ is the Hilbert function on the homogeneous coordinate ring of $Y$. For sufficiently large $N$, $H_Y(N)$ equals the Hilbert polynomial 
\begin{equation}\label{eq:hilbert-poly}
    P_Y(N)=\frac{\deg(Y)}{\dim(Y)!}N^{\dim(Y)}+O(N^{\dim (Y)-1}),
\end{equation}
for an implied constant depending on $Y$.

The set
\[\theta_N:=\{v_N((x_0,\ldots,x_n)):[x_0:\cdots:x_n]\in\theta\}\]
spans ${\rm Ann}(I_N)_{\Qbar}$. Indeed, $v_N$ induces a map $\theta\to\bP({\rm Ann}(I_N)_{\Qbar})\subset\bP(S^\vee_{N,\Qbar})$ and, if the claim were false, the image of this map would land in $\bP(V)$ for $V$ a proper $\Qbar$-subspace of ${\rm Ann}(I_N)_{\Qbar}$. In other words, there would exist $f\in S_{N,\Qbar}$ not in $I_{N,\Qbar}$ vanishing on $\theta$. Since $\theta\subset Y(\Qbar)$ is Zariski dense, $f$ would vanish on $Y(\Qbar)$, which is a contradiction.

Let $b_1,\ldots,b_{d_N}\in\theta_N$ be a basis for ${\rm Ann}(I_N)_{\Qbar}$ and write $b_i=v_N((x_{i,0},\ldots,x_{i,n}))$ for $x_i:=(x_{i,0},\ldots,x_{i,n})$ such that $[x_i]:=[x_{i,0}:\cdots:x_{i,n}]\in\theta$. Let $F$ be a finite extension of $K$ containing the $x_{i,j}$ such that $b_1,\ldots,b_{d_N}$ constitute a basis for ${\rm Ann}(I_N)_F$. Philippon--Sombra define the arithmetic Hilbert function
\[h_{\rm norm}(Y,N):=\sum_{v\in\Sigma_F}\frac{[F_v:\bQ_{p(v)}]}{[F:\bQ]}\log|b_1\wedge\cdots\wedge b_{d_N}|_v.\]
It is independent of the choice of basis of ${\rm Ann}(I_N)_F$ and the field $F$ \cite[D\'efinition II.1]{Philippon-Sombra}.

By Hadamard, for $v$ finite, 
\[|b_1\wedge\cdots\wedge b_{d_N}|_v\leq \prod_{i=1}^{d_N}||b_i||_v\leq\prod_{i=1}^{d_N}\max_j|x_{i,j}|^N_v\] 
whereas, for $v$ archimedean, by the multinomial theorem, we have
\[||b_i||_v=\left(\sum_{|\alpha|=N}|x_{i}^{\alpha}|^2_v\right)^{\frac{1}{2}}\leq\left(\sum_{|\alpha|=N}\binom{N}{\alpha}|x_{i}^{\alpha}|^2_v\right)^{\frac{1}{2}}=\left(\sum_{j=0}^n|x_{i,j}|^2_v\right)^{\frac{N}{2}}=||x_i||_v^N.\]
Thus,
\[h_{\rm norm}(Y,N)\leq N\sum_{i=1}^{d_N}h([x_i])\leq Nd_NB\]
and so, by (\ref{eq:hilbert-poly}),
\begin{equation}\label{eq:lim-sup}
    (\dim(Y)+1)!\limsup_{N\to\infty}\frac{h_{\rm norm}(Y,N)}{N^{\dim(Y)+1}}\leq (1+\dim(Y))\deg(Y)B.
\end{equation}
On the other hand, by \cite[Corollaire II.7]{Philippon-Sombra}, Philippon's projective height $h_P(Y)$ satisfies
\[h_P(Y)\leq(\dim(Y)+1)!\liminf_{N\to\infty}\frac{h_{\rm norm}(Y,N)}{N^{\dim(Y)+1}}+\frac{1}{2}(\dim(Y)+1)\deg(Y)\log(n+1),\]
which by (\ref{eq:lim-sup}) gives
\[h_P(Y)\leq(\dim(Y)+1)\deg(Y)B+\frac{1}{2}(\dim(Y)+1)\deg(Y)\log(n+1).\]
By \cite[Lemmas 2.32(2) and 2.34]{DKS} applied to the Chow form of $Y$,
\begin{equation*}
    h_{\rm Ch}(Y)\leq h_P(Y)+2(\dim Y+1)\deg(Y)\log(n+1)
\end{equation*}
(where we use that the degree of the Chow form is at most $(\dim Y+1)\deg(Y)$), and we conclude
\[h_{\rm Ch}(Y)\leq (\dim(Y)+1)\deg(Y)(B+5\log(n+1)/2)\]
as claimed.
\end{proof}

\begin{proof}[Proof of \Cref{teo:chow-height}]
By \Cref{lem:small-ht} applied to $\overline{\cA}_g$ and $\cL$ there exists $c_g>0$ and a Zariski dense $\theta\subset\cA_g(\Qbar)$ such that $h(s)\leq c_g$ for all $s\in\theta$. Let $U$ be the dense open subset of $\cA_g$ afforded to us by \Cref{lem:open}.

Let $\gamma \in\gGSp_{2g}(\bQ)^+$ and let $p_1,p_2$ denote the projections from $T_\gamma\subset\cA_g\times\cA_g$ to $\cA_g$. Since $p_1,p_2$ are finite and dominant, $T^\circ_\gamma:=T_\gamma\cap [U\times U]$ is dense open in $T_\gamma$ and $p_1^{-1}(\theta)$ is dense in $T_\gamma$. In particular, $\theta_\gamma:=p_1^{-1}(\theta)\cap T^\circ_\gamma$ is dense in $\overline{T}_\gamma$.

We have $h((s_1,s_2))=h(s_1)+h(s_2)$
for any $(s_1,s_2)\in\cA_g^2(\Qbar)$. Therefore, by \Cref{lem:open}, for any $s=(s_1,s_2)\in\theta_\gamma$, 
\[h(s)\leq (1+c_U)h(s_1)+c_U\log\deg(T_\gamma)\leq (1+c_U)c_g+c_U\log\deg(T_\gamma),\]
which is $\ll\log(\deg(T_\gamma))$. Thus, by \Cref{teo:Zhang}, 
\[h_{\rm Ch}(T_\gamma)\ll\deg(T_\gamma)\log(\deg(T_\gamma)),\]
as required.
\end{proof}

\section{Subpolynomial arithmetic count}\label{sec:arithcount}
Here and in the forthcoming \Cref{sec:geomcount}, we continue with the setting of \Cref{sec:end-atyp}: $V\subset\cA_g$ is a positive-dimensional irreducible subvariety defined over a number field $K$, 
$S=\langle V\rangle$, associated to a Shimura subdatum component $(\gG,X)$, and $Z$ is a special subvariety of complementary dimension.

In order to establish \Cref{teo:main}, we prove the following bound on the number of atypical points.
\begin{theorem}\label{teo:arith-counting}
    Let $\epsilon>0$. There exists $c:=c(\epsilon)>0$ such that
    \[\#{\rm HL}(V,Z)_D^{\rm atyp}\leq cD^\epsilon\text{ for all }D\in\bN.\]
\end{theorem}

 To obtain \Cref{teo:arith-counting}, we first apply our height bound from Section \ref{sec:height}.

\begin{lemma}\label{lem:ht+deg}
    There exists $c_h>0$ such that every point $p\in {\rm HL}(V,Z)_D$ satisfies 
    \[[K(p):K]\leq c_hD\text{ and }\ h(p)\leq c_hD^{2}.\]
\end{lemma}

\begin{proof}
    Let $p\in {\rm HL}(V,Z)_D$. By definition, there exists $\gamma\in\gG(\bQ)_+$ such that $\deg T_\gamma\leq D$ and $p$ is a component of $V\cap Z_\gamma$ which has degree $\ll D$. Since $T_\gamma$ is defined over a fixed number field and $Z$ is fixed, $Z_\gamma$ is defined over a field of uniformly bounded degree. Hence, $[K(p):K]\ll D$. 
    
    By \Cref{teo:chow-height}, there exists $c_1>0$ (independent of $\gamma$) such that $h_{\rm Ch}(T_\gamma)\leq c_1D^2$.
    Hence, by \Cref{arithbez}, there exists $c_2>0$ (independent of $\gamma$) such that $h_{\rm Ch}(Z_\gamma)\leq c_2D^2$. Thus, applying \Cref{arithbez} again, there exists $c_3>0$ (independent of $p$) such that
    \(h_{\rm Ch}(p)=h(p)\leq c_3D^2.\)

\end{proof}

We now perform a Pila--Zannier-type argument using our \Cref{mainMWcor} and the machinery of \cite{urbanik:CASP}. In what follows, {\it definable} means definable in the o-minimal structure $\bR_{\rm an,exp}$.

Let $\cF\subset X$ be a definable fundamental set for $\Gamma$ such that the restriction $\pi_\cF$ of $\pi$ to $\cF$ is definable \cite[Theorem 1.9]{kuy:ax-lindemann}. Let $\tilde{V}$ denote the definable subset $\pi^{-1}_\cF(V)$ of $\cF$. For each $p\in{\rm HL}(V,Z)_D^{\rm atyp}$ let $\tilde{p}\in\tilde{V}$ denote a lift of $p$ and let $\gM_p$ denote its special Mumford--Tate group. Define $X_p:=\gM_p(\bR)^+\tilde{p}$. Note that, in the terminology of \cite[Definition 3.1]{urbanik:CASP}, $\tilde{p}$ is defined (atypically) by $(\gM_p,X_p)$. As in \cite{urbanik:CASP}, we can and do assume that $(\gM_p,X_p)$ belongs to a fixed {\it type}. We fix a representative $(\gM_0,X_0)$ for this type. Let $W$ be a fixed weight-zero tensor construction as in Section \ref{appendix2}, independent of $p$, such that $\gM_p$ is the pointwise stabilizer in $\gSp_{2g}$ of $\Hdg_\bQ$ in $W(H_1(A_p,\bQ))$.

\begin{lemma}\label{lem:tensor}
 There exist $c_T,\delta_T>0$ and $r_0\in\bN$ such that the following holds:
 
 For each $p\in{\rm HL}(V,Z)_D^{\rm atyp}$ the corresponding $X_p$ is defined (see \cite[Definition 1.9]{urbanik:CASP}) by a tensor $w_p$ in a tensor construction $W'$ degree at most $r_0$ satisfying
 \[Q_{W'}(w_p,w_p)\leq c_TD^{\delta_T}.\]
\end{lemma}

\begin{proof}
    Write $\Lambda_p:=\Hdg_\bZ$ and define $\Delta_p=\disc_{Q_W}(\Lambda_p)$. By \Cref{mainMWcor}, \Cref{lem:ht+deg} and Faltings' height comparison \cite[p.356]{Fal83}, we have
    \(\Delta_p\ll D^{\delta}\), for some $\delta>0$ independent of $p$.

    The restriction of $Q_W$ to $\Lambda_p$ is integral and positive definite of rank at most $\dim W$. By integrality, the successive minima are bounded below by $1$. Therefore, by Minkowski's Second Theorem, the successive minima are $\ll\sqrt{\Delta_p}$. By the Reduced Basis Lemma, there exists a $\bZ$-basis $e_1,\ldots,e_r$ of $\Lambda_p$ satisfying
    \[Q_W(e_i,e_i)\ll\Delta_p\ll D^{\delta}\text{ for }i=1,\ldots,r.\]
    By construction, $\gM_p$ is the common stabilizer of $e_1,\ldots,e_r$ in $\gSp_{2g}$. Therefore, appending the polarization $Q$, whose stabilizer in $\gGL_{2g}$ is $\gSp_{2g}$ (by definition), we obtain a tensor
    \[w_p:=(Q,e_1,\ldots,e_r)\]
    whose stabilizer in $\gGL_{2g}$ is precisely $\gM_p$, and hence defines $X_p$. The lemma follows.
\end{proof}

Now replace $\gG$ with its base change to ${\Qbar}$ and let $\gL$ be the subgroup of $\gG$ stabilizing $\check{X}_0$ as a subvariety of $\check{X}$. Fix a quasi-projective embedding of $\gG/\gL$, thereby inducing a Weil height $H(\cdot)$ on $(\gG/\gL)(\Qbar)$. By \Cref{lem:tensor} and \cite[Proposition 3.2]{urbanik:CASP}, there exist $c_H,\delta_H>0$ and $d\in\bN$ such that for each $p\in {\rm HL}(V,Z)_D^{\rm atyp}$ we obtain $\beta_p\in(\gG/\gL)(\Qbar)$ satisfying
 \begin{itemize}
     \item[(i)] $[\bQ(\beta_p):\bQ]\leq d$,
     \item[(ii)] $H(\beta_p)\leq c_HD^{\delta_H}$, and
     \item[(iii)] $\beta_p\check{X}_0=\check{X}_p$. 
 \end{itemize}
 To simplify the counting argument below, we assume $c_H\geq 1$.

\begin{proof}[Proof of Theorem \ref{teo:arith-counting}]
Suppose, for the sake of obtaining a contradiction, there exists $\epsilon_0>0$ such that, for any $c>0$, there exists $D:=D(c)$ such that
\[\#{\rm HL}(V,Z)_D^{\rm atyp}> cD^{\epsilon_0}.\]

Consider the definable set
\begin{equation}\label{Dset}
    \cD:=\{(\beta,x)\in(\gG/\gL)(\bC)\times X:x\in \beta\check{X}_0\cap\tilde{V}\},
\end{equation}
which we consider a subset of $\bR^{n_1}\times\bR^{n_2}$ for some $n_1,n_2\in\bN$ via the quasi-projective (resp. Harish-Chandra) embedding of $\gG/\gL$ (resp. $X$) (introducing affine charts for the former, if necessary) and taking real and imaginary parts. 
Let $k:=d$ and $\epsilon:=\epsilon_0/\delta_H$, and let $c:=c(\cD,k,\epsilon)$ be the constant afforded to us by \cite[Theorem 2.18.1]{daw:survey} (a rephrasing of the \cite[Corollary 7.2]{HP16}) applied to $\cD$. 

Let $D:=D(cc^\epsilon_H)$. For each $p\in {\rm HL}(V,Z)_D^{\rm atyp}$ we have $(\beta_p,\tilde{p})\in\cD$. Moreover, each such tuple satisfies $[\bQ(\beta_p):\bQ]\leq k$ and (after possibly adjusting the constants to account for the different definitions of height) $H_d(\beta_p)\leq T:=c_HD^\delta_H$ (in the notation of \cite{daw:survey}). Therefore, by \cite[Theorem 2.18.1]{daw:survey} we conclude that there exists a continuous definable function $\gamma:[0,1]\to\cD$, real analytic on $(0,1)$, whose projection $\gamma_1$ (resp. $\gamma_2$) to $(\gG/\gL)(\bC)$ (resp. $\check{X}$) is semi-algebraic (resp. non-constant), such that $\gamma(0)$ is one of the tuples $(\beta_p,\tilde{p})$, which we denote $(\beta_0,x_0)$.

Now, an argument almost identical to the one appearing at the end of the proof of \cite[Theorem 14.3]{DR18} yields the desired contradiction. In short, we deduce that $x_0$ is contained in a positive-dimensional ``intersection component'' $A$ of $\pi^{-1}(V)$, by taking the Zariski closure $\overline{W}$ of the union of the $\gamma_1(t)\check{X}_0$ and taking an irreducible component of the intersection with $\pi^{-1}(V)$. Then $A$ is contained in a ``Zariski optimal'' intersection component $B$ satisfying $\delta_{\rm Zar}(B)\leq\delta_{\rm Zar}(A)$ and we let $Z_B$ denote the Zariski closure of $\pi(B)$. The (weak) Ax-Schanuel conjecture \cite[Theorem 1.1]{zbMATH07107179} and a calculation yields
\[\dim Z_B>\dim V+\dim\langle Z_B\rangle_{\rm ws}-\dim S.\]
In other words, $Z_B$, hence $\pi(x_0)$, is contained in $V^{\rm anom}$ which is the desired contradiction.   
\end{proof}

\begin{remark}
The argument above is quite flexible. For example, one can also prove the following: for any $\epsilon>0$ and $H\geq 1$, 
\[\#\{p\in(V\setminus V^{\rm anom})(\Qbar):\dim\langle p\rangle<\dim S-\dim V,\ h_F(A_p)\leq H\}\ll H^\epsilon.\]
Indeed, one can first run the argument with $h_F(A_p)\leq H$ and $[K(p):K]\leq d$ to obtain sets $\Sigma(H,d)$ of cardinality $\ll_\epsilon\max\{H,d\}^\epsilon$. However, these sets are Galois invariant, so $p\in\Sigma(H,d)$ implies 
\[[K(p):K]\leq \#\Sigma(H,d)\ll\max\{H,d\}^{1/2}\] 
for example. In particular, taking $d=[K(p):K]$, we obtain $[K(p):K]\ll H$, and the result follows. 
\end{remark}

\section{Polynomial geometric count}\label{sec:geomcount}

We continue with the notation and setting from the previous section, which was originally introduced in \Cref{sec:end-atyp}. In particular, we intersect $V$ with the special subvarieties $Z_\gamma$ inside a Shimura variety $S\subseteq \mathcal{A}_g$ in which $V$ is Hodge generic. In order to prove \Cref{teo:main}, we prove the following lower bound for the number of distinct intersections.

\begin{theorem}\label{teo:geom-count}
    For every nonempty analytic open subset $\Omega\subset V(\bC)$, there are constants $c_\Omega,\delta_\Omega >0$ such that
    \begin{equation}
         \# ({\rm HL}(V,Z)_D\cap \Omega )\geq c_\Omega D^{\delta_\Omega}
    \end{equation}
    for all $D \gg 0$.
\end{theorem}

\begin{remark}
    Bézout's theorem would predict that, counted with multiplicity and after taking the Zariski closure in some projective variety, $V\cap Z_\gamma$ has polynomially many points in the degree of the $Z_\gamma$. There are two difficulties in turning this heuristic into a point count as in \cref{teo:geom-count}: $Z_\gamma$ might have many self-intersections, or the intersections might occur \emph{at infinity}. Our approach below shows how to deal with both problems.
\end{remark}

By \cite[Theorem 18.2]{Bor91}, we may fix a Zariski open
$W\subset\bA^n$ and a dominant morphism
$u:W\to\mathbf{G}$ over $\bQ$ such that there exists
$r_0\in W(\bQ)$ satisfying $u(r_0)=1$.
We write $H$ for the usual naive height on
$\bA^n(\bQ)$ and let $\widetilde{V}=\pi^{-1}(V)$.

Let $\widetilde{\Omega}$ be a smooth non-empty open subset of $\pi^{-1}(\Omega)$ mapping injectively into $\Omega\setminus V^{\rm anom}$. As explained in Section \ref{sec:end-atyp}, a rational translate of $X_\gM$ has a zero-dimensional intersection with $\widetilde{\Omega}$. By \cite[Proposition 4.22]{2026arXiv260320272K},
therefore, after replacing $X_\gM$ by a rational
translate, we may assume that $X_\gM$ and $\widetilde{V}$
intersect transversely at a point $p_0$ of
$\widetilde{\Omega}$.

Let $a:=\dim X_\gM$ and $b:=\dim V$.
Since $a+b=\dim X$ and the intersection is transverse,
there exist local holomorphic coordinates
$(z,w)\in\bC^a\times\bC^b$ on a neighbourhood $N$ of
(and centered at) $p_0$ in which $X_\gM\cap N$ and
$\widetilde{V}\cap N$ are defined by $w=0$ and $z=0$,
respectively.

Fix a sufficiently small ball $B$ centered at $p_0$
such that $\overline{B}\subset N$ and $B\cap\widetilde{V}\subset\widetilde{\Omega}$. Then $\widetilde{V}_B:=\widetilde{V}\cap B$ is irreducible.
By continuity of the action of $\gG(\bR)^+$ on $X$
and compactness of $\overline{B}$, we have
$u(r)^{-1}B\subset N$ for all $r$ in some
neighbourhood $U\subset W(\bR)$ of $r_0$.
In particular, for $r\in U$, the intersection
$u(r)X_\gM\cap\widetilde{V}_B$ in the
above coordinates is
\[
\{(0,w)\in B:F(r,w)=0\},\quad
F(r,w):=\operatorname{pr}_w(u(r)^{-1}(0,w)).
\]
Since $u(r_0)=1$, we have $F(r_0,w)=w$ and hence the derivative (with respect to $w$) of $F(r_0,w)$ at $(r_0,0)$ is the identity map on $\bC^b$.
Therefore, by the implicit function theorem, after
shrinking $B$ and $U$, if necessary, the intersection
$u(r)X_\gM\cap\widetilde{V}_B$ consists of a single
point for every $r\in U$.

\begin{proposition}\label{prop:rk}
There exists $c_W>0$ and an infinite sequence $\{ r_{k} \}_{k = 0}^{\infty}$ of elements $r_{k} \in W(\mathbb{Q})$ satisfying
\begin{itemize}
\item[(i)] $u(r_{0}) = {\rm id}$; 
\item[(ii)] for $k=1,2,\ldots$, the intersection $u(r_{k}) X_{\mathbf{M}} \cap \widetilde{V}_{B}$ consists of a single point $p_k$, distinct from $p_0,\ldots,p_{k-1}$; 
\item[(iii)] for $k=0,1,2,\ldots$, we have $H(r_{k})\leq c_W(k+1)$.
\end{itemize}
\end{proposition}

\begin{proof}
By construction, there is nothing to prove for $k=0$. 
Therefore, suppose that $r_0,\ldots,r_{k-1}$ have been found satisfying (ii). We will obtain a point $r_k\in U$ such that $u(r_k)X_{\gM}$ does not contain any of the points $p_{0}, \hdots, p_{k-1}$.

To that end, consider the set
\[I:=\{(g,p)\in \mathbf G(\mathbb C)\times \check X : p\in g\check X_{\mathbf M}\}.
\]
It is complex algebraic: if
\[\Phi:\mathbf G(\mathbb C)\times \check X\longrightarrow \check X,
\qquad
(g,p)\longmapsto g^{-1}p,
\]
then
\(I=\Phi^{-1}(\check X_{\mathbf M}).\)
Therefore its inverse image under
\[u\times \operatorname{id}:W\times \check X
\longrightarrow
\mathbf G_{\mathbb C}\times \check X\]
is algebraic. Fix a projective embedding \(\check X\hookrightarrow \mathbb P^m\) and restrict $(u\times\id)^{-1}(I)$ to the finitely many standard affine charts of \(\mathbb P^m\). After taking real and imaginary parts, we obtain finitely many real algebraic subsets $A_1,\ldots,A_{m+1}$ of $\bR^n\times\bR^{2m}$
such that, for $p$ lying in the $i$th chart, the fiber of $A_i$ over $p$ is
\[
\{r\in\mathbb R^n:p\in u(r)\check X_{\mathbf M}\}
\]
and, moreover, this is a proper subset of \(\mathbb R^n\). Indeed, otherwise there would exist \(p\in\check X\) such that
\(
p\in u(r)\check X_{\mathbf M}
\)
for every \(r\in\mathbb R^n\). Since \(u\) is dominant, \(u(W(\mathbb R))\) is Zariski dense in \(\mathbf G_\bC\), and we would obtain
\(p\in \gamma \check X_{\mathbf M}
\)
for every \(\gamma \in \mathbf G(\mathbb C)\). Since \(\mathbf G(\mathbb C)\) acts transitively on \(\check X\), this would imply \(\check X_{\mathbf M}=\check X\), a contradiction. 

We consider the $A_1,\ldots,A_{m+1}$ as fibers of a single algebraic subset of $\bR^n\times\bR^{2m+1}$ by choosing distinct $t_1,\ldots,t_{m+1}\in\bR$ and defining $A$ to be the union of the sets $A_i\times\{t_i\}$. The availability of $r_k\in U$ as above, of suitably controlled height, now follows from Proposition \ref{prop:alg-fam} below applied to $A$.
\end{proof}

\begin{proposition}\label{prop:alg-fam}
    Let $A\subset\bR^n\times\bR^m$ be an algebraic set such that $A_x:=p_1(p^{-1}_2(x))\subsetneq\bR^n$ for all $x\in\bR^m$ where $p_1$ and $p_2$ denote the projections from $A$ to $\bR^n$ and $\bR^m$ respectively. 
    Given a non-empty Euclidean-open subset $U\subset\bR^n$ there exists $c>0$ such that the following holds: given $x_1,\ldots,x_k\in\bR^m$ there exists 
    \[y\in \bQ^n\cap (U\setminus(A_{x_1}\cup\cdots\cup A_{x_k}))\]
    satisfying $H(y)\leq ck$.   
\end{proposition}

To prove Proposition \ref{prop:alg-fam}, we will need the following elementary lemmas, the proofs of which we shall omit.

\begin{lemma}\label{lem:interval}
    Let $I\subset\bR$ be a non-empty open interval and let $D>0$. There exists $C>0$ such that the following holds: if $k,q\in\bN$ satisfy $q\geq Ck$, then 
    \[\#\{a/q\in I:a\in\bZ\}>Dk.\]
\end{lemma}

\begin{lemma}\label{lem:box}
    Let $P\in\bR[X_1,\ldots,X_n]$ be non-zero of total degree at most $D$ and let $A_1,\ldots,A_n$ be finite subsets of $\bR$, each containing more than $D$ elements. Then $P$ cannot vanish identically on $A_1\times\cdots\times A_n$.
\end{lemma}

\begin{proof}[Proof of Proposition \ref{prop:alg-fam}]

Write $Y_1,\ldots,Y_n$ (resp. $X_1,\ldots,X_m$) for the coordinates on $\bR^n$ (resp. $\bR^m$). Let
\[F_1,\ldots,F_r\in\bR[Y_1,\ldots,Y_n,X_1,\ldots,X_m]\]
be a set of polynomials defining $A$ (set-theoretically) and let $D$ denote the maximum of their total degrees in $Y_1,\ldots,Y_n$. Note that, for any $x\in\bR^m$ one of $F_j(Y,x)$ is non-zero, since $A_x\subsetneq\bR^n$. Thus, for each $i=1,\ldots,k$, we can choose $j(i)\in\{1,\ldots,r\}$ such that $P_i(Y):=F_{j(i)}(Y,x_i)$ is non-zero and vanishes on $A_{x_i}$. By definition, each $P_i$ has total degree at most $D$. Thus, $P:=P_1\cdots P_k$ is non-zero, has total degree at most $Dk$ and vanishes on $A_{x_1}\cup\cdots\cup A_{x_k}$.

Let $B:=I_1\times\cdots\times I_n$ be a product of non-empty bounded open intervals contained in $U\subset\bR^n$ and, for any $q\in\bN$, let
\[I_i(q):=\{a/q\in I_i:a\in\bZ\}.\]
By Lemma \ref{lem:interval}, there exists $C\in\bN$ depending only on $B$ and $D$ such that, if we choose $q=Ck$, then $\#I_i(q)>Dk$ for every $i=1,\ldots,n$. By Lemma \ref{lem:box}, there exists
\[y=(a_1/q,\ldots,a_n/q)\in I_1(q)\times\cdots\times I_n(q)\]
such that $P(y)\neq 0$. That is, $y\in \bQ^n\cap B\setminus(A_{x_1}\cup\cdots\cup A_{x_k})$. Since $B$ is bounded, there exists $c_B>0$ such that $H(y)\leq c_Bq=c_BCk$.
\end{proof}

\begin{proof}[Proof of \Cref{teo:geom-count}]
By abuse of notation, let $H$ also denote the naive height on $\gGSp_{2g}(\bQ)$. Since $u$ is algebraic, there exist $C,\alpha>0$ such that
\[H(u(r))\leq CH(r)^{\alpha}\]
for all $r\in W(\bQ)$. We can and do assume that $U$ and, hence, $u(U)$ are relatively compact. 

We apply \Cref{prop:rk} affording us $r_k\in W(\bQ)$ as above. We have distinct points $\pi(p_k)\in\Omega\cap Z_{u(r_k)}$ in the complement of $V^{\rm anom}$. On the other hand, by \Cref{degheightbound} below, there exist $C,\alpha>0$
\[\deg T_{u(r_k)}\leq cH(u(r_k))^\delta\leq cC^\delta H(r_k)^{\alpha\delta}\leq cC^\delta c_W^{\alpha\delta}(k+1)^{\alpha\delta}.\]
Thus, 
\[\#(\HL(V,Z)_D\cap\Omega)\gg D^{\frac{1}{\alpha\delta}}.\]
\end{proof}

\begin{lemma}\label{degheightbound}
Suppose $A$ is relatively compact. There exist $c,\delta>0$ such that, for any $\gamma \in A\cap \gG(\mathbb{Q})$
\[ \deg T_{\gamma} \leq cH(\gamma)^{\delta}.\]
\end{lemma}

\begin{proof}
Let $\mathbb{L}:=\operatorname{Hom}(p^*_1\mathbb{V},p^*_2\bV)$, considered as a variation of $\bZ$-Hodge structures. The special subvariety $T_{\gamma} \subset S \times S$ is the Hodge locus associated with $\gamma$, viewed as a Hodge vector for $\mathbb{L}$. From the polarization we obtain a bilinear form $ \bL_\bQ \times \bL_\bQ \to \mathbb{Q}$, which we also denote by $Q$, and we can define a map $\overline{Q} : \bL_\bQ \to \mathbb{Q}$ as follows: for each $v \in \bL_\bQ$ let $a(v)$ denote the least positive integer with the property that $a(v) v \in \bL$ and set $\overline{Q}(v) = Q(a(v) v, a(v) v) = a(v)^2 Q(v,v)$.

The Hecke operator $T_{\gamma}$ is maximal among special subvarieties of $S \times S$ strictly contained in $S \times S$, and therefore a component of the locus $\operatorname{NL}_{q} \subset S \times S$ (which is a union of strict special subvarieties), with $q:= \overline{Q}(\gamma)$, defined following the statement of \cite[Corollary 1.26]{arXiv:2412.08924}, which in this context is just
\[ \operatorname{NL}_{q} = \{ s \in (S \times S)(\mathbb{C}) : \exists\textrm{ an exceptional }h \in \mathbb{L}_{s}\textrm{ with }\overline{Q}(h) = q \} . \]

Then \cite[Corollary 1.26]{arXiv:2412.08924} says that there exist $c,\delta>0$ such that
\[ \deg T_{\gamma} \leq \deg \operatorname{NL}_{q} \leq cq^\delta = c(a(\gamma)^2Q(\gamma,\gamma))^\delta\ll a(\gamma)^{2\delta}, \]
where, for the last inequality, we use the fact that $Q$ is a continuous function on the relatively compact set $A$, hence absolutely bounded. Finally, $a(\gamma)$ is at most the product of the denominators of its entries, each of which is bounded by $H(\gamma)$, from which the claim is derived. 
\end{proof}

We conclude this section by recording how the statements announced in the introduction and in \Cref{sec:end-atyp} follow from the two counts we have just established, see also the outline of the strategy from \Cref{sec:strategy}.

\begin{proof}[Proof of \Cref{teo:main}]
It follows immediately by combining \Cref{teo:geom-count} and \Cref{teo:arith-counting}.
\end{proof}

\begin{proof}[Proof of \Cref{thm:intro1}]
    This is also a direct consequence of \Cref{teo:main}. As we have already explained, thanks to the geometric Zilber-Pink conjecture,  removing the positive dimensional atypical locus does not matter for the density questions. Observe also that the intersection points $V\cap Z_\gamma$ we produce are automatically defined over $\Qbar$. We therefore see that  $V(\gH)$ is analytically dense. 
\end{proof}

\begin{proof}[Proof of \Cref{BKUconj}]
    Let $V$ be Hodge generic in $S$, with $\mathbf G^{\mathrm{ad}}$
$\bQ$-simple, and suppose that its typical Hodge locus is nonempty.
Choose a typical special subvariety $W$ of $V$ and let
$Z=\langle W\rangle$ be its special closure in $S$. By typicality,
$\dim W=\dim V+\dim Z-\dim S$. If $\dim W>0$, the typical Hodge
locus is analytically dense by \cite[Theorem~1.9(ii)]{KU:density}.
We may therefore assume that $V$ and $Z$ have complementary
dimensions in $S$.

If $V$ is not defined over $\Qbar$, the result follows by \cite{zbMATH08209914}, as in \Cref{numberfield}. Otherwise, since $S$ is of abelian type, we may pass to a Hodge-type realization
$S_1\subset\mathcal A_g$ with the same adjoint datum: the two connected Shimura varieties have a common finite
\'etale cover, on which typicality and analytic density are preserved.
Write $V_1$ and $Z_1$ for the corresponding subvarieties of $S_1$.
By \Cref{teo:main}, the isolated points of intersection
with Hecke translates of $Z_1$ that are Hodge generic in the
corresponding translate are analytically dense in $V_1$.
On the smooth locus of $V_1$ these points are typical, since the
expected intersection dimension in $S_1$ is zero.
    
\end{proof}

\section{Further geometric applications}\label{moregeomaplications}

To end this paper, we discuss more moduli-theoretic applications. As in \Cref{intro:geomapp}, we restrict ourselves to density results, rather than statistical ones. Proofs are only sketched when needed, since the results are all direct consequences of \Cref{thm:intro1}. The only point is to provide examples of subvarieties of complementary dimension. Given abelian varieties $A,B$ over $\Qbar$, we write $A \sim B$ to denote an isogeny over $\Qbar$ between $A$ and $B$. All isogenies appearing below will be between \emph{principally polarized} abelian varieties and the isogenies preserve the polarizations up to scalar. We will not comment further on this point.

The following are corollaries of \Cref{thm:intro1}, itself a consequence of the the more precise \Cref{teo:main}.

\subsection{The special case of endomorphisms}
Endomorphisms form a particularly accessible part of the
Hodge-theoretic information encoded by the Mumford--Tate
group. We therefore also consider the weaker requirement
that no additional endomorphisms appear at the
intersection point. As usual, for an abelian variety $A$ (over an algebraically closed field), we write $\operatorname{End}(A)^0:=\operatorname{End}(A)\otimes_{\bZ}\bQ$.

\begin{definition}\label{def:endgen}
Let $E_Z$ denote the generic rational endomorphism algebra
along $Z$. A point
\[
    p\in V(\Qbar)\cap\bigcup_\gamma T_\gamma Z
\]
is \emph{endomorphism $\gH$-generic} if
\[
    \operatorname{End}(A_p)^0\simeq E_Z,
\]
where $A_p$ is the abelian variety corresponding to $p$.
We denote the set of such points by
$V(\gH)^{\operatorname{End}}$.
\end{definition}

Thus
\[
    V(\gH)\subseteq V(\gH)^{\operatorname{End}}.
\]
In the larger set, the endomorphism algebra does not
enlarge upon specialization, although the Mumford--Tate
group may still become smaller.

\begin{corollary}
Let $V\subset\mathcal{A}_g$ be an irreducible Hodge generic
subvariety defined over a number field.  If
    $\dim V+\dim\gX_\gH=\dim\mathcal{A}_g$,
    then $V(\gH)^{\operatorname{End}}$ is analytically
    dense in $V$.    
\end{corollary}

\begin{corollary}
Let $g\geq 2$, and let $V\subset\mathcal{A}_g$ be an
irreducible Hodge generic subvariety, defined over a
number field, with $\dim V\geq g-1$. The set of points
$v\in V(\Qbar)$ for which
\[
    A_v\sim E\times B,
\]
where $E$ is a non-CM elliptic curve,
$\dim B=g-1$ and $\operatorname{MT}(B)=\mathbf{GSp}_{2g-2}$
is analytically dense in $V$.

\end{corollary}
\begin{proof}
Intersect $V$ with Hecke translates of the image of $\mathcal{A}_1\times \mathcal{A}_{g-1}$ in $\mathcal{A}_g$ and apply \Cref{thm:intro1}.
\end{proof}

\subsection{More factorizations of Jacobians}\label{genus6}

\begin{corollary}
The locus of curves $C\in\mathcal{M}_6(\Qbar)$ for
which there exists a curve
$D\in\mathcal{M}_3(\Qbar)$ satisfying
\[
    J(C)\sim J(D)^2,
    \qquad
    \operatorname{End}(J(D))^0=\bQ,
\]
is analytically dense in $\mathcal{M}_6$.
In particular, these curves satisfy
\[
    \operatorname{End}(J(C))^0\simeq M_2(\bQ).
\]
\end{corollary}

\begin{proof}
Let $Z\subset\mathcal{A}_6$ be the image of the
morphism
\[
    \mathcal{A}_3\longrightarrow\mathcal{A}_6,
    \qquad B\longmapsto B^2,
\]
where $B^2$ carries the product polarization.
This is a Shimura subvariety of dimension $6$, with
generic rational endomorphism algebra $M_2(\bQ)$.
Since
\[
    \dim\mathcal{M}_6+\dim Z
    =15+6=21=\dim\mathcal{A}_6,
\]
\Cref{thm:intro1} gives a dense locus of curves
whose Jacobians are isogenous to $B^2$ with
$\operatorname{End}(B)^0=\bQ$. Moreover, such a $B$ is simple and it is well known that every simple principally polarized abelian threefold
is the Jacobian of a smooth genus-three curve.

\end{proof}

Another similar example comes from
the Shimura curve parametrizing $E^4$ in
$\mathcal{A}_4$. Since
$9+1=10$, the same argument gives an analytically
dense locus of genus-four curves whose Jacobians
are isogenous to the fourth power of a non-CM
elliptic curve. Their rational endomorphism algebra
is $M_4(\bQ)$.

\begin{corollary}
For $(a,b)=(5,6)$ or $(4,9)$, the locus of curves
$C\in\mathcal{M}_{a+b}(\Qbar)$ whose Jacobians are
isogenous to a product $A\times B$, where
\[
    \dim A=a,\qquad \dim B=b,\qquad
    \operatorname{End}(A)^0
    =\operatorname{End}(B)^0=\bQ,
\]
is analytically dense in $\mathcal{M}_{a+b}$.
Both factors are absolutely simple, and
\[
    \operatorname{End}(J(C))^0\simeq\bQ\times\bQ.
\]
\end{corollary}

\begin{proof}
The image of
$\mathcal{A}_a\times\mathcal{A}_b$
in $\mathcal{A}_{a+b}$ has codimension $ab$ and
generic rational endomorphism algebra
$\bQ\times\bQ$. The complementary-dimension
condition is
\[
    ab=3(a+b)-3,
    \qquad\text{equivalently}\qquad
    (a-3)(b-3)=6.
\]
It holds for $(a,b)=(5,6)$ and $(4,9)$.
The conclusion therefore follows from
\Cref{thm:intro1}. The equality of the
endomorphism algebras ensures that both factors
are absolutely simple; their different dimensions
ensure that they are not isogenous.
\end{proof}

\subsection{A corollary on families of K3 surfaces}

\begin{corollary}

Let $V$ be a geometrically irreducible subvariety of the moduli space of primitively polarized K3 surfaces of a fixed degree, defined over a number field. Assume that
the primitive cohomology has full algebraic monodromy along $V$.
The set $v \in V(\Qbar)$ such that $\mathcal{X}_v$ has Picard rank equal to $ \dim V+1$ is analytically dense in $V$.
\end{corollary}
 \begin{proof}The period map identifies the polarized
moduli space locally with an open part of the $19$-dimensional orthogonal Shimura variety. Here we have one sub-Shimura for each possible dimension and we are intersecting $V$ with Hecke translates of the special subvariety associated to $\operatorname{SO}(2,19-\dim V) \subset \operatorname{SO}(2,19)$, which parametrizes K3s of Picard rank at least $20- (19-\dim V)=\dim V +1$. A jump in Picard rank would make the intersection atypical. So we can apply our main theorem about the existence of typical intersections (after embedding everything in some $\mathcal{A}_g$, via Kuga--Satake).
 \end{proof}

\bibliographystyle{amsalpha-initials}
\bibliography{ZP}

\Addresses

\end{document}